\documentclass[onefignum,onetabnum]{siamart251216}

\usepackage{amssymb,mathtools}
\usepackage{booktabs}
\usepackage{graphicx}
\usepackage{microtype}
\usepackage{xcolor}

\hypersetup{
  pdftitle={A Massively Parallel Three-Grid Multiscale Preconditioner on GPUs for High-Contrast Flow Problems},
  pdfauthor={Wentian Zhong, Shubin Fu, and Xiang Zhong},
  colorlinks=true,
  linkcolor=blue!55!black,
  citecolor=blue!55!black,
  urlcolor=blue!55!black
}

\newsiamremark{remark}{Remark}

\title{A Massively Parallel Three-Grid\\ Multiscale Preconditioner on GPUs\\ for High-Contrast Flow Problems}
\author{Wentian Zhong\thanks{Department of Applied Mathematics, The Hong Kong Polytechnic University, Hung Hom, Kowloon, Hong Kong, and School of Mathematical Sciences, Eastern Institute of Technology, Ningbo, Zhejiang 315200, China (\email{wentian.zhong@connect.polyu.hk}).}
\and Shubin Fu\thanks{Corresponding author. School of Mathematical Sciences, Eastern Institute of Technology, Ningbo, Zhejiang 315200, China (\email{sfu@eitech.edu.cn}).}
\and Xiang Zhong\thanks{Department of Mathematics, The Chinese University of Hong Kong, Shatin, Hong Kong SAR, China (\email{xiangzhong@cuhk.edu.hk}).}}
\headers{Massively Parallel Three-Grid Multiscale Preconditioner}{W. Zhong, S. Fu, and X. Zhong}

\begin{document}
\maketitle

\begin{abstract}
Multiscale preconditioners with spectral coarse spaces are robust for elliptic problems in high-contrast media, but the local eigenproblems that define their coarse spaces dominate the setup cost and are poorly suited to GPUs. We propose a three-grid multiscale preconditioner in which no eigenproblem is posed on the fine grid. Its coarse space is constructed directly from the connected high-conductivity components of each coarse block: the basis functions are indicator functions of these components and of the remaining background, and the coarse matrix is assembled explicitly from the fine-grid coefficients. This coarse space is further reduced to a small final space by local spectral problems posed on the coarse space, so that both the setup and the solve can run entirely on GPUs. We prove that, with the directly constructed coarse space, the condition number of the two-grid preconditioner is bounded independently of the contrast and of the problem size, and that this robustness carries over to the three-grid preconditioner. Numerical experiments for three-dimensional coefficient fields with contrasts up to $10^6$ confirm that the directly constructed space attains iteration counts comparable to those of a spectral space of the same dimension at a significantly lower setup cost. Problems with $1024^3$ unknowns are solved on a single NVIDIA A100 GPU within $8.2$ seconds, and problems with $2048^3$ unknowns on eight A100 GPUs within $13.14$ seconds, considerably faster than with the GPU multigrid solvers of hypre and AmgX.
\end{abstract}



\section{Introduction}\label{sec:intro}

Subsurface flow and transport in heterogeneous porous media are central to reservoir simulation, CO$_2$ sequestration, nuclear waste disposal, and groundwater remediation. The permeability of geological formations often varies over several orders of magnitude and contains connected structures, such as channels and fractures, whose length is comparable to the size of the domain. Resolving these features requires geocellular models with up to billions of cells, on which the flow equations have to be solved repeatedly, particularly in multiphase, inverse, and uncertainty quantification studies that involve many forward simulations.

The discretization of these equations leads to large sparse linear systems, which are severely ill-conditioned because of the high contrast of the permeability. For three-dimensional problems with billions of unknowns, the memory required by sparse direct solvers \cite{MUMPS2001} grows rapidly, and preconditioned iterative methods \cite{Saad2003} are the methods of choice. Their efficiency is determined by the robustness of the preconditioner with respect to the heterogeneity of the coefficient. Standard two-level domain decomposition and multigrid preconditioners may converge slowly for high-contrast coefficients, because their coarse spaces may not represent the low-energy modes associated with high-conductivity structures, and their iteration counts then grow with the contrast.

Several lines of work address this difficulty by modifying the coarse space. Nonstandard coarse spaces adapted to discontinuous coefficients were introduced in \cite{DryjaSarkisWidlund1996,Sarkis1997}, and coarse spaces spanned by multiscale basis functions in \cite{AarnesHou2002,GrahamLechnerScheichl2007,GrahamScheichl2007}; related multiscale solvers have also been developed for reservoir simulation \cite{WangHajibeygiTchelepi2014,ManeaSewallTchelepi2016}. Coarse spaces enriched by eigenfunctions of local spectral problems lead to preconditioners that are robust for general high-contrast media \cite{GalvisEfendiev2010,GalvisEfendiev2010b,EfendievGalvisLazarovWillems2012,NatafXiangDoleanSpillane2011,DoleanNatafScheichlSpillane2012,SpillaneEtAl2014}. This spectral approach has also been incorporated into adaptive BDDC, FETI-DP, and GDSW methods \cite{MandelSousedik2007,KlawonnRadtkeRheinbach2015,KimChungWang2017,HeinleinKlawonnKnepperRheinbach2019} and into multilevel spectral methods \cite{EfendievGalvisVassilevski2011,KalchevEtAl2016,AlDaasEtAl2021,BastianEtAl2022}, and such coarse spaces can also be constructed algebraically from the assembled matrix \cite{HeinleinSmetana2025,AlDaasEtAl2025}. In the overlapping Schwarz and generalized multiscale finite element frameworks \cite{GalvisEfendiev2010,EfendievGalvisHou2013,SpillaneEtAl2014}, the coarse basis functions are continuous: the local eigenfunctions are multiplied by a partition of unity subordinate to an overlapping cover of the domain, so that the basis functions of neighboring coarse blocks overlap. Based on the cell-centered discretization, our previous work developed preconditioners that converge almost independently of the contrast: an efficient two-grid multiscale preconditioner \cite{FuChungZhao2024}, a robust two-level overlapping preconditioner \cite{YeFuChungHuang2024}, and a multilevel preconditioner based on a nested sequence of spectral subspaces \cite{YeFuChungHuang2025}.

In these cell-centered methods, each spectral basis function is supported in a single coarse block, so that no partition of unity is needed, the basis functions may be discontinuous across the block boundaries, and the local spectral problems are small and independent of each other. These properties make the setup naturally parallel, and the multilevel preconditioner of \cite{YeFuChungHuang2025} scales to $1024^3$ unknowns on CPU clusters. Porting these preconditioners to GPUs, however, is less straightforward. GPUs are efficient for large numbers of simple and regular operations, as demonstrated by the GPU implementations of multigrid and algebraic multigrid solvers \cite{BellDaltonOlson2012,NaumovEtAl2015,FalgoutEtAl2021}, and the solve phase of a multiscale preconditioner, which consists of stencil operations and vector updates, is of this kind. The solution of the local spectral problems is not, despite the properties above. Every coarse block requires several eigenpairs of a local generalized eigenproblem whose dimension equals the number of fine cells in the block, typically several thousand in three dimensions, and these eigenpairs are computed by shift-and-invert iterations involving sparse factorizations and triangular solves, which expose little parallelism and access memory irregularly. In the multilevel setting of \cite{YeFuChungHuang2025}, this most expensive set of eigenproblems is the one posed on the fine grid.

One way to avoid the local eigenvalue problems is to learn the coarse space with neural networks \cite{RaissiPerdikarisKarniadakis2019,LuEtAl2021DeepXDE,LuEtAl2021DeepONet}, which have been applied to predict multiscale basis functions and coarse-scale parameters \cite{WangEtAl2019,WangEtAl2020,ChanElsheikh2018,PadmanabhaZabaras2021}, to learn the transfer operators of multigrid methods \cite{KatrutsaDaulbaevOseledets2017,GreenfeldEtAl2019,LuzEtAl2020}, and to approximate generalized multiscale coarse spaces for high-contrast Darcy flow \cite{LiuFuZhouYeChung2026}. In this paper, we follow a different route and develop a three-grid multiscale preconditioner whose basis functions are constructed by operations that are as inexpensive and as regular as those of the solve phase, without training and without sacrificing the robustness of the spectral construction.

The key observation is that, for high-contrast media, the eigenfunctions associated with the small eigenvalues of a local spectral problem are almost constant on each connected high-conductivity region of the coarse block. We therefore construct the multiscale basis functions directly as indicator functions of these regions and of the background, without solving any local problem, and assemble the coarse matrix explicitly from the fine-grid operator. Since the dimension of this coarse space grows with the problem size, we further compress it by local spectral problems posed on the coarse space, which are much smaller than their counterparts on the fine grid. In this way, eigenvalue problems are only solved where they are inexpensive, and both the setup and the solve can run entirely on GPUs. We prove that the condition number of the two-grid preconditioner with the directly constructed coarse space is bounded independently of the contrast, and that this robustness carries over to the three-grid preconditioner, in which the coarse problem is solved inexactly.

The performance of the method is demonstrated on three-dimensional high-contrast coefficient fields with channels and inclusions. The directly constructed coarse space attains iteration counts comparable to those of a spectral coarse space of the same dimension, while reducing the setup time significantly. The three-grid preconditioner solves problems with $1024^3$ unknowns on a single NVIDIA A100 GPU within $8.2$ seconds and problems with $2048^3$ unknowns on eight A100 GPUs within $13.14$ seconds, and its iteration counts remain nearly constant as the problem size increases. It is robust with respect to the contrast and considerably faster than the GPU multigrid solvers in hypre \cite{hypre,FalgoutEtAl2021} and AmgX \cite{NaumovEtAl2015}.

The rest of this paper is organized as follows. In Section~\ref{sec:model}, we introduce the model problem and its discretization. In Section~\ref{sec:precond}, we present the three-grid preconditioner, whose multiscale spaces are constructed in Section~\ref{sec:spaces}. In Section~\ref{sec:analysis}, we prove the robustness of the resulting preconditioners with respect to the contrast, and in Section~\ref{sec:gpu}, we describe their implementation on one and several GPUs. Numerical results are reported in Section~\ref{sec:results}, and conclusions are drawn in Section~\ref{sec:conclusion}.

\section{Model problem and discretization}\label{sec:model}

Let $\Omega\subset\mathbb R^3$ be a rectangular domain. We consider the elliptic problem
\begin{equation}\label{eq:pde}
-\nabla\cdot(\kappa\nabla u)=f\quad\text{in }\Omega,\qquad u=0\quad\text{on }\partial\Omega,
\end{equation}
where $\kappa$ is a scalar permeability field satisfying $1\le\kappa\le\eta$ with a large contrast $\eta$. The high-conductivity regions, in which $\kappa$ is close to $\eta$, form channels, layers, and inclusions of arbitrary shape that are embedded in a low-conductivity background and may extend over large parts of the domain.

\begin{figure}[t]
\centering
\includegraphics[width=0.92\linewidth]{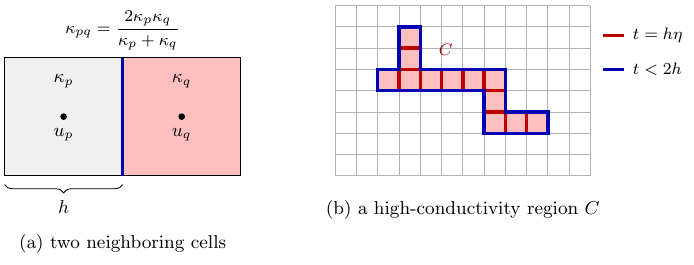}
\caption{Two-dimensional illustration of the discretization. (a) Two neighboring cells are coupled through the harmonic average \eqref{eq:trans} of their permeabilities. (b) A connected high-conductivity region $C$: the faces inside $C$ carry weights of order $h\eta$, whereas the faces on its boundary carry weights smaller than $2h$, so that the vector $\mathbf 1_C$ has the small Rayleigh quotient \eqref{eq:lowmode}.}
\label{fig:fd}
\end{figure}

Let $\mathcal T_h$ be a uniform Cartesian partition of $\Omega$ into cubic cells of edge length $h$, and assume that $\kappa$ is constant on every cell, $\kappa|_\tau=\kappa_\tau$. We discretize \eqref{eq:pde} by the cell-centered finite-difference method, with the unknown $u_p$ located at the center of the cell $p\in\mathcal T_h$. For two cells $p$ and $q$ sharing a face (Figure~\ref{fig:fd}(a)), the permeability on this face is approximated by the harmonic average
\begin{equation}\label{eq:trans}
\kappa_{pq}=\frac{2\kappa_p\kappa_q}{\kappa_p+\kappa_q},
\end{equation}
and the finite-difference equation at the cell $p$ reads
\begin{equation}\label{eq:fd}
\frac{1}{h^2}\sum_{q\in\mathcal N(p)}\kappa_{pq}\,(u_p-u_q)+\frac{2n_p}{h^2}\,\kappa_p\,u_p=f_p ,
\end{equation}
where $\mathcal N(p)$ is the set of cells sharing a face with $p$, $n_p$ is the number of faces of $p$ on $\partial\Omega$, and $f_p$ is the value of $f$ at the center of $p$. The second term on the left-hand side results from the homogeneous Dirichlet condition imposed on the boundary faces at distance $h/2$ from the cell center. Multiplying \eqref{eq:fd} by the cell volume $h^3$, we obtain the linear system
\begin{equation}\label{eq:system}
Au=b,\qquad b_p=h^3f_p ,
\end{equation}
whose matrix is characterized by
\begin{equation}\label{eq:energy}
v^TAw=\sum_{(p,q)\in\mathcal F_h^0}t_{pq}\,(v_p-v_q)(w_p-w_q)+\sum_{p\in\mathcal T_h}\beta_p\,v_pw_p,\qquad t_{pq}=h\,\kappa_{pq},\quad \beta_p=2n_ph\,\kappa_p ,
\end{equation}
where $\mathcal F_h^0$ is the set of pairs of neighboring cells; in particular, $A$ is symmetric and positive definite. On Cartesian grids, the same linear system is obtained from the lowest-order Raviart--Thomas mixed finite element method when the velocity mass matrix is evaluated by the trapezoidal rule and the velocity is eliminated \cite{ArbogastWheelerYotov1997,ChenChungHeSun2020,FuChungZhao2024,YeFuChungHuang2025}, so that a locally mass-conservative velocity can be recovered from $u$.

The energy form \eqref{eq:energy} also reveals the source of the difficulty. Faces inside a high-conductivity region carry weights $t_{pq}$ of order $h\eta$, whereas every face that separates such a region from the background carries a weight smaller than $2h$, since the harmonic average \eqref{eq:trans} is dominated by the smaller permeability (Figure~\ref{fig:fd}(b)). Let $C\subset\mathcal T_h$ be a connected high-conductivity region that does not touch $\partial\Omega$, and let $\mathbf 1_C$ denote the vector that equals one on the cells of $C$ and vanishes elsewhere. Only the faces on the boundary of $C$ contribute to $\mathbf 1_C^TA\mathbf 1_C$, while every diagonal entry of $A$ in $C$ is of order $h\eta$; with $D=\operatorname{diag}(A)$, the Rayleigh quotient therefore satisfies
\begin{equation}\label{eq:lowmode}
\frac{\mathbf 1_C^TA\mathbf 1_C}{\mathbf 1_C^TD\mathbf 1_C}=O\Bigl(\frac{|\partial C|}{\eta\,|C|}\Bigr),
\end{equation}
where $|C|$ is the number of cells of $C$ and $|\partial C|$ the number of its boundary faces. Each connected high-conductivity region thus generates an eigenmode of $D^{-1}A$ whose eigenvalue scales as $\eta^{-1}$. Local relaxation cannot damp these modes, and a coarse space that is robust with respect to the contrast must contain them. This requirement determines both the structure of the preconditioner presented in Section~\ref{sec:precond} and the multiscale spaces constructed in Section~\ref{sec:spaces}.

\section{Three-grid multiscale preconditioner}\label{sec:precond}

\begin{figure}[t]
\centering
\includegraphics[width=0.78\linewidth]{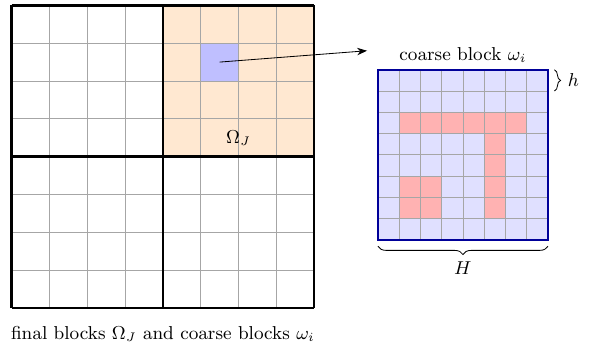}
\caption{A two-dimensional illustration of the hierarchical grids with $g=4$. Each final block $\Omega_J$ (thick lines) consists of $g^d$ coarse blocks $\omega_i$, and each coarse block consists of $(H/h)^d$ fine cells; the high-conductivity cells are shaded.}
\label{fig:hierarchy}
\end{figure}

In this section, we present a three-grid preconditioner for the linear system \eqref{eq:system}. According to the discussion in Section~\ref{sec:model}, a robust preconditioner has to combine a smoother with a correction in a coarse space that contains the low-energy modes \eqref{eq:lowmode}. For large problems, such a coarse space is still too large to be treated by a direct solver, and a much smaller final space is therefore introduced, which leads to a preconditioner on three nested grids. The fine grid $\mathcal T_h$ is partitioned into nonoverlapping cubic coarse blocks $\omega_i$, $i=1,\ldots,n_c$, of edge length $H$, and the coarse blocks are further grouped into nonoverlapping final blocks $\Omega_J$, $J=1,\ldots,n_f$, each of which consists of $g^3$ coarse blocks; see Figure~\ref{fig:hierarchy} for an illustration. On each coarse block $\omega_i$, we construct a local multiscale space $V_i$ of dimension $K_i$, and the coarse space $V_c=\bigoplus_iV_i$ is represented by the prolongation matrix $P\in\mathbb R^{N\times N_c}$ whose columns are the multiscale basis functions. On each final block $\Omega_J$, we select $q$ vectors of the coarse space supported in $\Omega_J$, and these vectors form the columns of a block-diagonal matrix $Q\in\mathbb R^{N_c\times N_f}$. The corresponding coarse and final matrices are defined by the Galerkin products
\begin{equation}\label{eq:Ac}
A_c=P^TAP,\qquad A_f=Q^TA_cQ .
\end{equation}
The constructions of $V_i$ and $Q$ will be introduced in Section~\ref{sec:spaces}; here we require only that $N_f\ll N_c\ll N$.

We start from the two-grid preconditioner, which consists of two components, a smoother to remove the high-frequency errors and a coarse-grid correction to exchange global information. For the smoother, we use the Chebyshev polynomial $S=s_\nu(D^{-1}A)D^{-1}$ of degree $\nu$ in the Jacobi-preconditioned operator \cite{AdamsBrezinaHuTuminaro2003}, where $D=\operatorname{diag}(A)$. Since $A$ is diagonally dominant, the spectrum of $D^{-1}A$ lies in $(0,2]$ for any permeability field, so the Chebyshev interval can be fixed in advance and no eigenvalue estimate is needed. Given a residual $r$, the two-grid preconditioner $B_{\rm 2G}$ reads
\begin{equation}\label{eq:2g}
z_1=Sr,\qquad z_2=z_1+PA_c^{-1}P^T(r-Az_1),\qquad B_{\rm 2G}r=z_2+S(r-Az_2).
\end{equation}
The smoother efficiently reduces the error components associated with large eigenvalues of $D^{-1}A$, while the low-energy modes \eqref{eq:lowmode} have to be removed by the coarse-grid correction.

\begin{figure}[t]
\centering
\includegraphics[width=\linewidth]{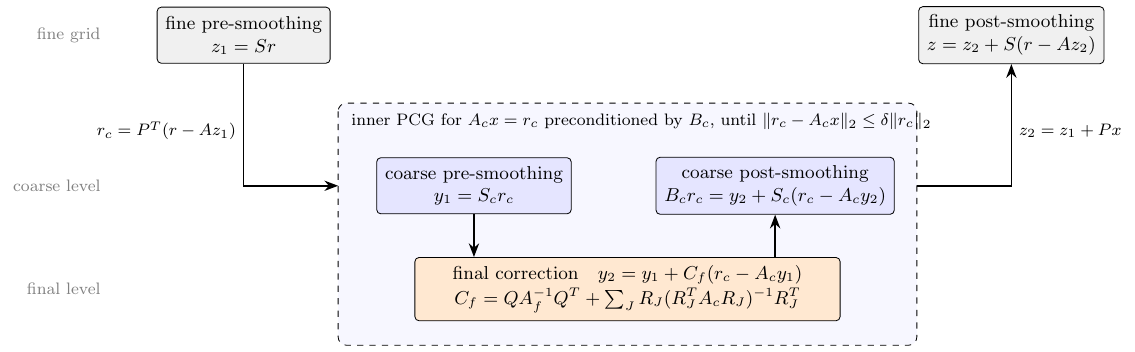}
\caption{One application $z=B_{\rm 3G}r$ of the three-grid preconditioner. The coarse problem is solved approximately by an inner preconditioned conjugate gradient iteration, whose preconditioner $B_c$ combines the coarse-grid smoothing with the final-grid correction $C_f$.}
\label{fig:flow}
\end{figure}

The dimension of $V_c$, however, grows in proportion to the number of fine cells, and solving the coarse problem exactly becomes unaffordable for large problems. We therefore solve the coarse problem
\begin{equation}\label{eq:coarseproblem}
A_cx=P^T(r-Az_1)
\end{equation}
only approximately by the preconditioned conjugate gradient method, starting from zero and stopping once the relative residual is below a tolerance $\delta$. The preconditioner of this inner iteration is again of two-grid type,
\begin{equation}\label{eq:Bc}
y_1=S_cr_c,\qquad y_2=y_1+C_f(r_c-A_cy_1),\qquad B_cr_c=y_2+S_c(r_c-A_cy_2),
\end{equation}
where $S_c$ is a Chebyshev smoother based on the block diagonal of $A_c$, with one $K_i\times K_i$ block per coarse block, and $C_f=QA_f^{-1}Q^T$ is the correction on the final grid, which will be slightly enriched in Section~\ref{sec:lsc}. Replacing $A_c^{-1}$ in \eqref{eq:2g} by this inner iteration yields the three-grid preconditioner $B_{\rm 3G}$, whose main steps are summarized in Figure~\ref{fig:flow}. Among all matrices involved, only the small final matrix $A_f$ is factorized; the remaining operations are smoothing steps and transfers between neighboring levels.

Since the inner iteration is terminated by a residual criterion, $B_{\rm 3G}$ varies slightly across applications. We therefore use the flexible conjugate gradient method \cite{Notay2000} as the outer iteration, which retains the convergence of the conjugate gradient method for such variable preconditioners.

\section{Construction of the multiscale spaces}\label{sec:spaces}

\begin{figure}[t]
\centering
\includegraphics[width=0.9\linewidth]{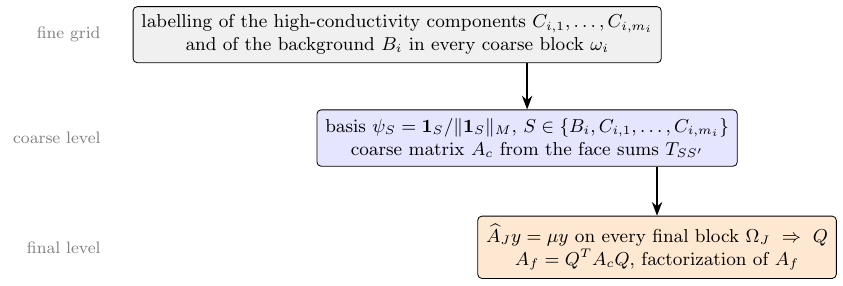}
\caption{Construction of the coarse space $V_c$ and the final space $Q$ in the setup stage.}
\label{fig:setup}
\end{figure}

In this section, we construct the coarse space $V_c$ and the final space $Q$. We first recall the local spectral problems of \cite{FuChungZhao2024,YeFuChungHuang2025} and examine their eigenfunctions (Section~\ref{sec:spectral}), which leads to a coarse space constructed directly from the permeability field without solving any local problem (Section~\ref{sec:direct}). The final space is then obtained from local spectral problems posed on this coarse space (Section~\ref{sec:final}) and complemented by a local spectral correction (Section~\ref{sec:lsc}). The resulting steps of the setup stage are summarized in Figure~\ref{fig:setup}.

\subsection{Local spectral problems}\label{sec:spectral}
For a coarse block $\omega_i$, let $A_i^N$ be the matrix assembled from \eqref{eq:energy} with the interior faces of $\omega_i$ only, and let $M_i=3h\operatorname{diag}(\kappa_\tau)_{\tau\in\omega_i}$. The spectral coarse spaces of \cite{FuChungZhao2024,YeFuChungHuang2025} are based on the local eigenvalue problem
\begin{equation}\label{eq:localeig}
A_i^Nv=\lambda M_iv .
\end{equation}
Let $0=\lambda_1\le\lambda_2\le\cdots$ be its eigenvalues and $v_1,v_2,\ldots$ the corresponding eigenvectors, where $v_1$ is constant on $\omega_i$. The local spectral space is spanned by the first $L_i$ eigenvectors $v_1,\ldots,v_{L_i}$, where $L_i$ is chosen such that all eigenvalues below a prescribed tolerance are included.

\begin{figure}[t]
\centering
\includegraphics[width=\linewidth]{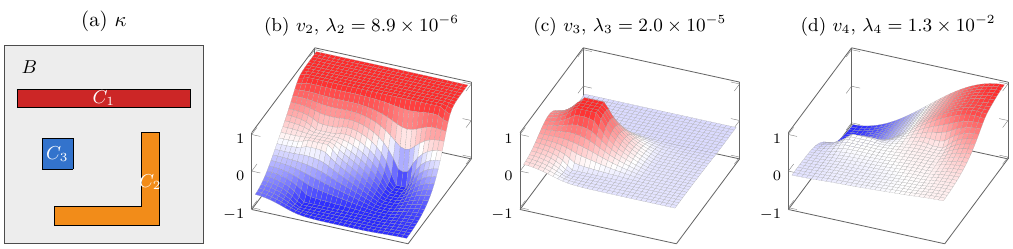}
\caption{A two-dimensional example of the local spectral problem \eqref{eq:localeig} on a block of $32\times32$ cells with $\eta=10^4$ and $M_i=\operatorname{diag}(\kappa_\tau)$. (a) The high-conductivity components $C_1,C_2,C_3$ and the background $B$. (b)--(d) The eigenvectors $v_2$, $v_3$, and $v_4$, normalized to maximum modulus one; $\lambda_2$ and $\lambda_3$ lie below the spectral gap, and $\lambda_4$ lies above it.}
\label{fig:localeig}
\end{figure}

Figure~\ref{fig:localeig} illustrates the structure of these eigenvectors for a local permeability field with three high-conductivity regions and $\eta=10^4$. Besides $\lambda_1=0$, there are two eigenvalues of order $\eta^{-1}$, namely $\lambda_2=8.9\times10^{-6}$ and $\lambda_3=2.0\times10^{-5}$, whereas $\lambda_4=1.3\times10^{-2}$ is larger by almost three orders of magnitude. The eigenvectors $v_2$ and $v_3$ below this gap are nearly constant on each high-conductivity region and vary smoothly only in the background, whereas $v_4$ varies within the high-conductivity regions themselves. This behavior is precisely the one predicted by the Rayleigh quotient \eqref{eq:lowmode}. A coarse block with $m$ disconnected high-conductivity regions has $m$ eigenvalues below the gap, including $\lambda_1$ (see \cite[Section~4.2]{ZhouZhongYeChung2026} for a characterization of these eigenvalues and a contrast-independent lower bound for the remaining ones), and as the contrast increases, the corresponding eigenvectors approach the span of the indicator functions of these regions and of the background. The information that makes the spectral space robust is therefore determined by the geometry of the high-conductivity regions, which suggests constructing the multiscale basis functions directly from these regions.

\subsection{Directly constructed coarse space}\label{sec:direct}
\begin{figure}[t]
\centering
\includegraphics[width=\linewidth]{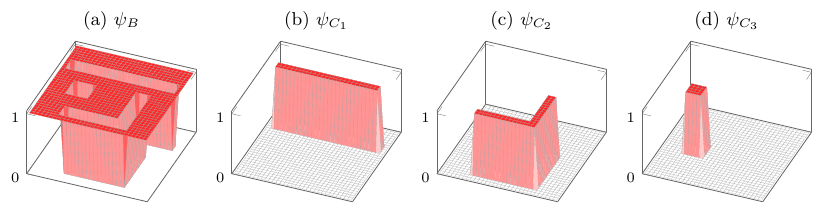}
\caption{Basis functions \eqref{eq:psi} of the directly constructed coarse space for the block of Figure~\ref{fig:localeig}(a), normalized to maximum one. Their supports cover the block, so that their sum is the constant function, i.e., the first eigenvector $v_1$ of \eqref{eq:localeig}.}
\label{fig:basis}
\end{figure}

Since the eigenvectors below the spectral gap are determined by the high-conductivity regions of a coarse block, we construct the local multiscale space of each coarse block directly from these regions, without solving \eqref{eq:localeig}. Let $\mathcal H_i$ be the set of high-conductivity cells in $\omega_i$, i.e., the cells whose permeability is larger than a threshold $\kappa_*$, and let $C_{i,1},\ldots,C_{i,m_i}$ be the connected components of $\mathcal H_i$, ordered by decreasing size, and let $B_i=\omega_i\setminus\mathcal H_i$ be the background. The local multiscale space is then defined as
\begin{equation}\label{eq:direct}
V_i=\operatorname{span}\{\mathbf 1_{B_i},\mathbf 1_{C_{i,1}},\ldots,\mathbf 1_{C_{i,m_i}}\},\qquad K_i=m_i+1 .
\end{equation}
Since the supports in \eqref{eq:direct} partition $\omega_i$, the space $V_i$ contains the constant, and it reduces to the standard piecewise constant space if $\mathcal H_i=\emptyset$. Moreover, the normalized indicator functions
\begin{equation}\label{eq:psi}
\psi_S=\frac{\mathbf 1_S}{\|\mathbf 1_S\|_{M}},\qquad \|\mathbf 1_S\|_M^2=3h\sum_{\tau\in S}\kappa_\tau,
\end{equation}
with $S\in\{B_i,C_{i,1},\ldots,C_{i,m_i}\}$, form an $M$-orthonormal basis of $V_i$, where $M=3h\operatorname{diag}(\kappa_\tau)_{\tau\in\mathcal T_h}$. For the block of Figure~\ref{fig:localeig}, these basis functions are shown in Figure~\ref{fig:basis}; in contrast to the eigenvectors of \eqref{eq:localeig}, each of them is constant on its support and vanishes elsewhere. A high-conductivity region that extends over several coarse blocks is cut into pieces by the block boundaries, and its indicator function is the sum of the basis functions of these pieces; therefore, the corresponding low-energy mode is also contained in $V_c$.

Another advantage of the disjoint supports is that the coarse matrix can be written down explicitly. According to \eqref{eq:energy}, a fine face contributes to $\psi_S^TA\psi_{S'}$ only if its two cells belong to $S$ and $S'$, respectively. Hence, for two different supports $S$ and $S'$,
\begin{equation}\label{eq:galerkin}
(A_c)_{SS'}=-\frac{T_{SS'}}{\|\mathbf 1_S\|_M\|\mathbf 1_{S'}\|_M},\qquad T_{SS'}=\sum_{(p,q)\in\mathcal F_h^0,\;p\in S,\;q\in S'}t_{pq},
\end{equation}
and the diagonal entries follow from the row sums together with the boundary weights $\beta_p$. In other words, $A_c$ has the same structure as the fine-grid matrix, but on a graph whose nodes are the supports and whose edge weights are the summed face weights between them. The construction of the coarse space and of $A_c$ thus only requires a connected-component labelling of each coarse block and one sweep over the fine faces; no local matrix needs to be formed and no local problem needs to be solved.

\begin{remark}\label{rem:conforming}
The construction exploits the cell-centered discretization in two ways. First, the discrete functions are piecewise constant on the cells, as are the pressures of the equivalent mixed method, so that functions supported in nonoverlapping coarse blocks belong to the discrete space without any continuity requirement across the block boundaries; this is the reason why, as mentioned in Section~\ref{sec:intro}, no partition of unity is needed. Second, within a coarse block, the indicator function of any union of cells is admissible, and its jumps enter the energy \eqref{eq:energy} only through the face weights $t_{pq}$, which are smaller than $2h$ on every face adjacent to the low-conductivity background. The indicator functions in \eqref{eq:direct} are therefore coarse basis functions with disjoint supports and low energy, which yields the orthogonality of the basis and the explicit Galerkin matrix \eqref{eq:galerkin}.
\end{remark}

\begin{remark}\label{rem:background}
A coarse block with $m$ high-conductivity components has $m$ eigenvalues below the spectral gap, whereas the directly constructed space has $K_i=m+1$ basis functions in this block. The spectral space of the same dimension therefore consists of the $m$ eigenvectors below the gap and one eigenvector above it. The eigenvectors below the gap and the functions in \eqref{eq:direct} carry the same information on the high-conductivity regions, which is responsible for the robustness with respect to the contrast. They differ in the background, where the eigenvectors vary smoothly while the functions in \eqref{eq:direct} are constant on $B_i$, but the background carries a weight of order $\eta^{-1}$ relative to the high-conductivity regions in the norm induced by $M_i$. The remaining basis function is of a different nature in the two spaces: in the directly constructed space, it separates the background from the components, whereas in the spectral space, it is the first eigenvector above the gap, which can vary smoothly in the background. Neither function is needed for the robustness, but both improve the approximation of smooth error components.
\end{remark}

\subsection{Local spectral problems on the coarse space}\label{sec:final}
\begin{figure}[t]
\centering
\includegraphics[width=0.46\linewidth]{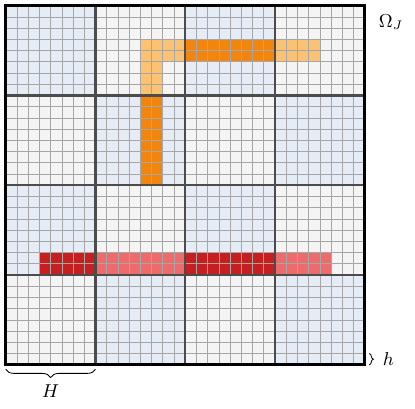}
\caption{A two-dimensional final block $\Omega_J$ of $4\times4$ coarse blocks with $8\times8$ cells each. Each colored region is the support of one basis function $\psi_S$: the background of a coarse block (light) or a piece of one of the two high-conductivity channels, which are cut by the boundaries of the coarse blocks (red and orange).}
\label{fig:coarsegrid}
\end{figure}

As in \cite{YeFuChungHuang2025}, the final space is obtained from local spectral problems, which are now posed on the coarse space rather than on the fine grid. For a final block $\Omega_J$, let $P_J$ collect the basis functions \eqref{eq:psi} supported in $\Omega_J$, and let $A_J^N$ be the matrix assembled from \eqref{eq:energy} with the interior faces of $\Omega_J$. Since the basis \eqref{eq:psi} is $M$-orthonormal, projecting the local spectral problem onto $V_c$ yields the standard symmetric eigenvalue problem
\begin{equation}\label{eq:third}
\widehat A_J\,y=\mu\,y,\qquad \widehat A_J=P_J^TA_J^NP_J .
\end{equation}
The eigenvectors corresponding to the $q$ smallest eigenvalues of \eqref{eq:third} form the diagonal block of $Q$ associated with $\Omega_J$. Posing \eqref{eq:third} in the coarse space rather than on the fine grid is essential for the efficiency of the construction. Its dimension $\sum_{\omega_i\subset\Omega_J}K_i\approx g^3\bar K$, where $\bar K$ is the average number of basis functions per coarse block, is determined by the coarse blocks contained in $\Omega_J$ and does not depend on the resolution inside them, whereas the corresponding problem on the fine grid has dimension $(gH/h)^3$. Since $\widehat A_J$ is the Galerkin matrix \eqref{eq:galerkin} restricted to $\Omega_J$, \eqref{eq:third} has one unknown per support in $\Omega_J$; for the two-dimensional final block in Figure~\ref{fig:coarsegrid}, these are $24$ unknowns, compared with $1024$ fine cells. The eigenvalue problems of all final blocks are therefore small and independent, and they can be solved simultaneously on the GPU. At the same time, the eigenvectors compress a space that already resolves the high-conductivity regions, so that the spectral selection operates only on the information relevant for the low-energy modes.

\subsection{Local spectral correction}\label{sec:lsc}
The number $q$ of eigenvectors is the same for all final blocks, whereas the number of low-energy modes depends on the permeability field. If a final block contains many disconnected high-conductivity regions, the problem \eqref{eq:third} may have more than $q$ small eigenvalues that are well separated from the rest of the spectrum. The eigenvectors beyond the first $q$ are then neither captured by the final space nor damped by the coarse-grid smoother, and the inner iteration converges slowly. Increasing $q$ for all final blocks would enlarge $A_f$ and its factorization everywhere. Instead, we treat these modes locally. If the eigenvalues of \eqref{eq:third} satisfy $\mu_{k+1}\ge10\,\mu_k$ for some $k>q$, we collect the eigenvectors $q+1,\ldots,k$, with $k$ the largest such index, in a matrix $R_J$ and enrich the final-grid correction as
\begin{equation}\label{eq:Cf}
C_f=QA_f^{-1}Q^T+\sum_JR_J\bigl(R_J^TA_cR_J\bigr)^{-1}R_J^T ,
\end{equation}
where the sum only involves the final blocks in which such a gap exists. Because these modes are associated with high-conductivity regions inside $\Omega_J$, their coupling to the neighboring final blocks is weak, and the block-diagonal treatment is sufficient. The matrices $R_J^TA_cR_J$ are small and are inverted once in the setup stage, and $A_f$ remains unchanged. For permeability fields without such gaps, \eqref{eq:Cf} reduces to $C_f=QA_f^{-1}Q^T$.

\section{Convergence analysis}\label{sec:analysis}
In this section, we show that the two-grid preconditioner \eqref{eq:2g} with the directly constructed coarse space is robust with respect to the contrast and that this robustness carries over to the three-grid preconditioner. The analysis is based on the two-grid theory of \cite{FalgoutVassilevskiZikatanov2005,XuZikatanov2017}, in which the convergence is determined by how well every vector can be approximated in the coarse space in a norm induced by the smoother. We assume that $\kappa\ge1$ and that there is a constant $\rho\ge1$, independent of the contrast, such that
\begin{equation}\label{eq:rho}
\kappa_\tau\le\rho\quad\text{for }\tau\in B_i,\qquad \max_{\tau\in C_{i,j}}\kappa_\tau\le\rho\min_{\tau\in C_{i,j}}\kappa_\tau
\end{equation}
for all $i$ and $j$. For binary fields, such as those of Section~\ref{sec:results}, \eqref{eq:rho} holds with $\rho=1$ for every threshold $1<\kappa_*<\eta$. The geometry enters through discrete Poincar\'e constants. For a set $G$ of cells, let $\mathcal F(G)$ be the set of pairs of neighboring cells in $G$, and let $c_P(G)$ be the smallest constant such that
\begin{equation}\label{eq:poincare}
\sum_{\tau\in G}\bigl(w_\tau-\bar w_G\bigr)^2\le c_P(G)\sum_{(p,q)\in\mathcal F(G)}(w_p-w_q)^2\qquad\text{for all }w,
\end{equation}
where $\bar w_G$ is the mean value of $w$ on $G$. For a connected set $G$, $c_P(G)^{-1}$ is the smallest nonzero eigenvalue of the graph Laplacian of $G$; for a coarse block, $c_P(\omega_i)=\bigl(2-2\cos(\pi h/H)\bigr)^{-1}\approx H^2/(\pi^2h^2)$. These constants depend only on the shape of $G$ and not on the permeability.

\begin{lemma}\label{lem:smoother}
Let $p_\nu(\lambda)=1-\lambda s_\nu(\lambda)$ be the Chebyshev polynomial of degree $\nu$ on an interval $[a,2]$, $0<a<2$, normalized by $p_\nu(0)=1$, and let $\bar S=2S-SAS$ be the symmetrized smoother. Then $\|I-SA\|_A<1$, $\bar S$ is symmetric positive definite, and
\begin{equation}\label{eq:smoother}
w^T\bar S^{-1}w\le\gamma_\nu^{-1}\,w^TDw\quad\text{for all }w,\qquad \gamma_\nu=\min_{0\le\lambda\le2}\frac{1-p_\nu(\lambda)^2}{\lambda}>0 .
\end{equation}
\end{lemma}

\begin{proof}
Let $X=D^{-1/2}AD^{-1/2}$, whose spectrum $\sigma(X)$ lies in $(0,2]$. Since $D^{-1}A=D^{-1/2}XD^{1/2}$, we have $S=D^{-1/2}s_\nu(X)D^{-1/2}$, $I-SA=D^{-1/2}p_\nu(X)D^{1/2}$, and $\bar S=D^{-1/2}\phi_\nu(X)D^{-1/2}$ with $\phi_\nu(\lambda)=(1-p_\nu(\lambda)^2)/\lambda=2s_\nu(\lambda)-\lambda s_\nu(\lambda)^2$. On $[a,2]$, $|p_\nu|$ is bounded by $1/T_\nu\bigl((2+a)/(2-a)\bigr)<1$, where $T_\nu$ is the Chebyshev polynomial of the first kind, and on $(0,a)$, $p_\nu$ decreases monotonically from $1$ to $p_\nu(a)$. Hence $|p_\nu|<1$ on $(0,2]$, and $\|I-SA\|_A=\max_{\lambda\in\sigma(X)}|p_\nu(\lambda)|<1$. Moreover, $\phi_\nu$ is positive on $(0,2]$ with $\phi_\nu(0)=-2p_\nu'(0)>0$, so that $\gamma_\nu>0$ and $\phi_\nu(X)\ge\gamma_\nu I$. Therefore $\bar S$ is symmetric positive definite, and \eqref{eq:smoother} follows from $w^T\bar S^{-1}w=(D^{1/2}w)^T\phi_\nu(X)^{-1}D^{1/2}w$.
\end{proof}

\begin{theorem}\label{thm:2g}
Under assumption \eqref{eq:rho}, the two-grid preconditioner $B_{\rm 2G}$ with the coarse space \eqref{eq:direct} is symmetric positive definite, and the eigenvalues of $B_{\rm 2G}A$ lie in $[1/\mathcal K,1]$ with
\begin{equation}\label{eq:K}
\mathcal K=\frac{12\rho\,c_*}{\gamma_\nu},\qquad c_*=\max_i\Bigl(c_P(\omega_i)+\max_jc_P(C_{i,j})\Bigr).
\end{equation}
In particular, for fixed $H/h$ and uniformly bounded $\rho$, the condition number of $B_{\rm 2G}A$ is bounded by $\mathcal K$, independently of the contrast and of the number of unknowns.
\end{theorem}

\begin{proof}
By \eqref{eq:2g}, the error propagation operator is $I-B_{\rm 2G}A=(I-SA)(I-\Pi_A)(I-SA)$, where $\Pi_A=PA_c^{-1}P^TA$ is the $A$-orthogonal projection onto $V_c$. Since $\bar S$ is symmetric positive definite by Lemma~\ref{lem:smoother}, the two-grid theory \cite{FalgoutVassilevskiZikatanov2005,XuZikatanov2017} shows that $I-B_{\rm 2G}A$ is symmetric and positive semidefinite in the $A$-inner product and that its largest eigenvalue equals $1-1/\mathcal K_{\rm TG}$, where
\begin{equation*}
\mathcal K_{\rm TG}=\max_{v\ne0}\min_{w\in V_c}\frac{(v-w)^T\bar S^{-1}(v-w)}{v^TAv}.
\end{equation*}
Hence the eigenvalues of $B_{\rm 2G}A$ lie in $[1/\mathcal K_{\rm TG},1]$, so that the symmetric matrix $B_{\rm 2G}$ is positive definite, and it suffices to show $\mathcal K_{\rm TG}\le\mathcal K$. Since the harmonic average \eqref{eq:trans} is bounded by $2\min(\kappa_p,\kappa_q)$, \eqref{eq:energy} gives $D_{pp}\le12h\kappa_p$, that is, $D\le4M$. We choose $w=\Pi v$, the $M$-orthogonal projection of $v$ onto $V_c$. On every support $G$ in \eqref{eq:direct}, $\|v-\Pi v\|_{M,G}^2=3h\min_{c\in\mathbb R}\sum_{\tau\in G}\kappa_\tau(v_\tau-c)^2$, so that every constant $c$ yields an upper bound. For a component $C=C_{i,j}$, we take $c=\bar v_C$; every face in $\mathcal F(C)$ carries a weight $t_{pq}\ge h\min_C\kappa$, because the harmonic average is not smaller than the smaller of the two values, and \eqref{eq:rho} and \eqref{eq:poincare} yield
\begin{equation*}
\|v-\Pi v\|_{M,C}^2\le3h\max_C\kappa\sum_{\tau\in C}(v_\tau-\bar v_C)^2\le3\rho\,c_P(C)\sum_{(p,q)\in\mathcal F(C)}t_{pq}(v_p-v_q)^2 .
\end{equation*}
For the background $B_i$, we take $c=\bar v_{\omega_i}$; since $\kappa_\tau\le\rho$ on $B_i$ and, because $\kappa\ge1$, every face in $\mathcal F(\omega_i)$ carries a weight $t_{pq}\ge h$, \eqref{eq:poincare} gives
\begin{equation*}
\|v-\Pi v\|_{M,B_i}^2\le3h\rho\sum_{\tau\in B_i}(v_\tau-\bar v_{\omega_i})^2\le3h\rho\sum_{\tau\in\omega_i}(v_\tau-\bar v_{\omega_i})^2\le3\rho\,c_P(\omega_i)\,v^TA_i^Nv .
\end{equation*}
Since the sets $\mathcal F(C_{i,j})$ are disjoint subsets of the interior faces of $\omega_i$, the sum of these estimates over the supports of $\omega_i$ is bounded by $3\rho\bigl(c_P(\omega_i)+\max_jc_P(C_{i,j})\bigr)v^TA_i^Nv$. Summing over the coarse blocks and using $\sum_iv^TA_i^Nv\le v^TAv$, we obtain $\|v-\Pi v\|_D^2\le4\|v-\Pi v\|_M^2\le12\rho\,c_*\,v^TAv$, and Lemma~\ref{lem:smoother} gives $\mathcal K_{\rm TG}\le\mathcal K$.
\end{proof}

Theorem~\ref{thm:2g} shows that the coarse space \eqref{eq:direct} removes the dependence on the contrast without any eigenvalue computation: the bound \eqref{eq:K} involves only the block size $H/h$ and the shapes of the components inside each coarse block. In particular, a high-conductivity region that extends over many coarse blocks enters \eqref{eq:K} only through the Poincar\'e constants of its pieces, since the coarse functions are not required to be continuous across the block boundaries (Remark~\ref{rem:conforming}). Moreover, a single basis function suffices for the background even if the components divide it into several disconnected parts, because every interior face of $\omega_i$ carries a weight of at least $h$, so that the Poincar\'e inequality on the whole block bounds the background part of $v-\Pi v$ by the energy. For the spectral space of Section~\ref{sec:spectral}, the same argument with the $M_i$-orthogonal projection onto the first $L_i$ eigenvectors of \eqref{eq:localeig} gives the bound $4/(\gamma_\nu\min_i\lambda_{L_i+1})$, so that the Poincar\'e constants in \eqref{eq:K} take over the role of the inverse of the first eigenvalue above the gap.

The three-grid preconditioner is an inexact two-grid preconditioner in the sense of \cite{Notay2007,XuZhang2022}: the Galerkin coarse problem \eqref{eq:coarseproblem} is solved approximately by an inner iteration with the preconditioner $B_c$. In the analysis, the eigenvectors of the local spectral correction are included in the final space, so that $C_f$ is the Galerkin correction on this space. Then $B_c$ has the same structure as $B_{\rm 2G}$, with the final space in place of the coarse space, and the argument of Theorem~\ref{thm:2g} shows that $B_c$ is symmetric positive definite and that the eigenvalues of $B_cA_c$ lie in $[1/\mathcal K_c,1]$ with a constant $\mathcal K_c\ge1$, which is estimated in Remark~\ref{rem:final}; we set $\sigma_c=1-1/\mathcal K_c$.

\begin{proposition}\label{prop:3g}
Let the coarse problem \eqref{eq:coarseproblem} be solved by $m\ge1$ inner iterations starting from zero.
\begin{enumerate}
\item[(a)] If the inner iteration is the stationary iteration $x\leftarrow x+B_c(r_c-A_cx)$, then $B_{\rm 3G}$ is symmetric positive definite, and the eigenvalues of $B_{\rm 3G}A$ lie in $[(1-\sigma_c^m)/\mathcal K,1]$.
\item[(b)] If the inner iteration is the conjugate gradient method preconditioned by $B_c$, then $\|e-B_{\rm 3G}Ae\|_A\le(1-1/\mathcal K+\varepsilon_m)\|e\|_A$ for every $e$, where $\varepsilon_m=2\bigl((\sqrt{\mathcal K_c}-1)/(\sqrt{\mathcal K_c}+1)\bigr)^m$, and the iterates of the flexible conjugate gradient method satisfy
\begin{equation}\label{eq:fcg}
\|u-u_k\|_A\le\Bigl(1-\frac1{\mathcal K}+\varepsilon_m\Bigr)^k\|u-u_0\|_A .
\end{equation}
\end{enumerate}
\end{proposition}

\begin{proof}
(a) With $E_c=I-B_cA_c$, the stationary iteration returns $\widehat B_c^{-1}r_c$ with $\widehat B_c^{-1}=\sum_{j=0}^{m-1}E_c^jB_c=(I-E_c^m)A_c^{-1}$. Since $E_c$ is self-adjoint in the $A_c$-inner product with eigenvalues in $[0,\sigma_c]$, the matrix $\widehat B_c$ is symmetric positive definite, and the eigenvalues of $\widehat B_c^{-1}A_c$ lie in $[1-\sigma_c^m,1]$. Hence $B_{\rm 3G}$ is a symmetric positive definite inexact two-grid preconditioner with the coarse matrix $\widehat B_c$, and the perturbation estimate \cite[Theorem~2.2]{Notay2007}, see also \cite[(3.1)]{XuZhang2022}, together with Theorem~\ref{thm:2g} gives
\begin{align*}
\lambda_{\max}(B_{\rm 3G}A)&\le\max\bigl\{1,\lambda_{\max}(\widehat B_c^{-1}A_c)\bigr\}\,\lambda_{\max}(B_{\rm 2G}A)\le1,\\
\lambda_{\min}(B_{\rm 3G}A)&\ge\min\bigl\{1,\lambda_{\min}(\widehat B_c^{-1}A_c)\bigr\}\,\lambda_{\min}(B_{\rm 2G}A)\ge\frac{1-\sigma_c^m}{\mathcal K}.
\end{align*}
(b) Let $r_c=P^TA(I-SA)e$, and let $\tilde x$ be the result of the inner iteration. Subtracting the three-grid correction from the two-grid correction, we obtain
\begin{equation*}
e-B_{\rm 3G}Ae=(I-B_{\rm 2G}A)e+(I-SA)P\bigl(A_c^{-1}r_c-\tilde x\bigr).
\end{equation*}
The first term is bounded by $(1-1/\mathcal K)\|e\|_A$ by Theorem~\ref{thm:2g}. Since the preconditioned conjugate gradient method minimizes the $A_c$-norm of the error over the Krylov subspace, $\|A_c^{-1}r_c-\tilde x\|_{A_c}\le\varepsilon_m\|A_c^{-1}r_c\|_{A_c}$. Together with $\|I-SA\|_A\le1$ (Lemma~\ref{lem:smoother}), $\|Py\|_A=\|y\|_{A_c}$, and $\|A_c^{-1}r_c\|_{A_c}=\|\Pi_A(I-SA)e\|_A\le\|e\|_A$, this bounds the second term by $\varepsilon_m\|e\|_A$. In the flexible conjugate gradient method, let $e_k=u-u_k$ and $z_k=B_{\rm 3G}Ae_k$. For $k\ge1$, the new search direction $d_k$ is obtained by $A$-orthogonalizing $z_k$ against $d_{k-1}$, and since $(e_k,d_{k-1})_A=(d_k,d_{k-1})_A=0$, the line search along $d_k$ minimizes the $A$-norm of the error over $e_k-\operatorname{span}\{z_k,d_{k-1}\}$; for $k=0$, the line search along $d_0=z_0$ minimizes it over $e_0-\operatorname{span}\{z_0\}$. In both cases, $\|e_{k+1}\|_A\le\|e_k-z_k\|_A\le(1-1/\mathcal K+\varepsilon_m)\|e_k\|_A$, and \eqref{eq:fcg} follows.
\end{proof}

For part (b), the outer iteration converges as soon as $\varepsilon_m<1/\mathcal K$. In both cases, a number of inner iterations that depends only on $\mathcal K$ and $\mathcal K_c$ preserves the robustness of the two-grid preconditioner; sharper two-sided bounds for inexact two-grid methods with linear coarse solvers can be found in \cite{XuZhang2022}. The robustness of the three-grid preconditioner thus reduces to a bound for the constant $\mathcal K_c$ of the inner two-grid preconditioner \eqref{eq:Bc}, which is given in Remark~\ref{rem:final}.

\begin{remark}\label{rem:final}
Let $D_c$ be the block diagonal of $A_c$. Since coarse blocks are coupled only through common faces, they can be colored with two colors such that no two blocks of the same color are coupled; consequently, $A_c\le2D_c$, the spectrum of the block-Jacobi operator $D_c^{-1}A_c$ underlying $S_c$ also lies in $(0,2]$, and Lemma~\ref{lem:smoother} applies to $S_c$ with a constant $\gamma_{\nu_c}$. Moreover, because the basis \eqref{eq:psi} is $M$-orthonormal and $A\le2D\le8M$, we have $A_c\le8I$ and hence $D_c\le8I$. Let $q_J$ be the number of eigenvectors of \eqref{eq:third} that span the final space in $\Omega_J$, that is, $q_J=k$ in the final blocks with a local spectral correction and $q_J=q$ otherwise. The Euclidean projection $\Pi_Q$ onto these eigenvectors approximates every $v_c$ with $|v_c-\Pi_Qv_c|^2\le\bigl(\min_J\mu^{(J)}_{q_J+1}\bigr)^{-1}v_c^TA_cv_c$, which together with $D_c\le8I$ gives $\mathcal K_c\le8/\bigl(\gamma_{\nu_c}\min_J\mu^{(J)}_{q_J+1}\bigr)$. The eigenvalues of \eqref{eq:third} below the gap belong to the low-energy modes \eqref{eq:lowmode} of the high-conductivity regions in $\Omega_J$, and the criterion of Section~\ref{sec:lsc} places $\mu^{(J)}_{q_J+1}$ above this gap. In this way, the local spectral correction keeps $\mathcal K_c$, and hence the number of inner iterations in Proposition~\ref{prop:3g}, from deteriorating when a final block contains more than $q$ such regions.
\end{remark}
\section{GPU implementation}\label{sec:gpu}
In this section, we describe the GPU implementation used in the strong scaling tests of Section~\ref{sec:perf}. Each stage of the algorithm maps onto regular, local operations. We present the data layout and the matrix-free operators (Section~\ref{sec:layout}), the setup (Section~\ref{sec:setup}), the choice of precision (Section~\ref{sec:prec}), and the distribution over several GPUs (Section~\ref{sec:multi}).

\subsection{Data layout and matrix-free operators}\label{sec:layout}
Every fine cell is described by one byte, whose highest bit stores the class of the cell and whose remaining bits store the index of the support in \eqref{eq:direct} to which the cell belongs. The fine-grid matrix is never assembled: its action, its diagonal, and the smoother are evaluated from the bytes of a cell and of its six neighbors, using the face weights \eqref{eq:energy}. Each thread processes one column of cells in the $z$-direction, so that consecutive threads access consecutive cells in the $x$-direction. The prolongation $P$ and the restriction $P^T$ use the same bytes together with one scaling factor $\|\mathbf 1_S\|_M^{-1}$ per coarse unknown, so that no basis vector is stored. As a result, the memory footprint of the solver is dominated by the vectors of the outer iteration and of the smoother and amounts to about $60$ bytes per unknown.

\subsection{Setup}\label{sec:setup}
The connected components of all coarse blocks are labelled simultaneously, with one thread block per coarse block. The cells of a block are loaded into shared memory, connected by a union-find procedure over the faces inside the block, and the components are ranked by size before the labels are written back. The Galerkin matrix \eqref{eq:galerkin} is then accumulated in double precision in one sweep over the fine faces, in which every face adds its weight to the entry of the two supports it connects. The block diagonal of $A_c$ used by the coarse-grid smoother is inverted block by block.

The local eigenvalue problems \eqref{eq:third} are grouped by matrix size and solved independently in batches with cuSOLVER. Since the sparsity pattern of $A_f=Q^TA_cQ$ is determined by the adjacency of the final blocks and the number of basis functions per block, the symbolic analysis can proceed concurrently with the local eigenvalue problems. Once $Q$ is available, we assemble $A_f$ and compute its multifrontal Cholesky factorization. At each level of the elimination tree, the Schur complements of independent small fronts are updated in batches.

\begin{remark}\label{rem:cost}
Except for the factorization of the final matrix, the setup requires $O(N)$ operations. The labelling of the components and the assembly of $A_c$ require $O(1)$ operations per fine cell. The eigenvalue problem \eqref{eq:third} of a final block has dimension about $g^3\bar K$, so that its dense factorization requires $O(g^9\bar K^3)$ operations, that is, $O\bigl(g^6\bar K^3(h/H)^3\bigr)$ operations per fine cell. A sparse factorization of the fine-grid problem \eqref{eq:localeig} in a coarse block, in contrast, requires $O\bigl((H/h)^6\bigr)$ operations with a nested dissection ordering, that is, $O\bigl((H/h)^3\bigr)$ operations per fine cell, before any iteration of the eigensolver is carried out. For fixed $g$ and $\bar K$, the cost per fine cell of the local spectral problems therefore decreases with the block size $H/h$ when they are posed on the coarse space and increases with $H/h$ when they are posed on the fine grid, and the former is smaller as soon as $g\bar K^{1/2}<H/h$. The final matrix has the dimension $N_f=q\,(h/(gH))^3N$, which is smaller than $N$ by the factor $(gH/h)^3/q$.
\end{remark}

\subsection{Precision}\label{sec:prec}
The fine-grid smoother and the factorization of $A_f$ use single precision to reduce memory traffic and storage. We accumulate the Galerkin matrices in double precision and use double precision for the local eigenvalue problems, the inner and outer iterations, and the residuals. For large grids and high contrast, the double-precision rounding of the iterate itself limits the attainable residual. The iterate is then stored as the sum of a double-precision and a single-precision part, the latter accumulating the rounding errors of the updates.

\subsection{Multi-GPU parallelization}\label{sec:multi}
On several GPUs, the domain is partitioned into slabs along the $z$-direction, each consisting of complete layers of final blocks. Neighboring GPUs exchange the fine and coarse unknowns adjacent to the slab boundaries by direct transfers. The inner products in the outer and inner iterations require global reductions. For the factorization of $A_f$, each GPU eliminates a subtree independently and passes its Schur complement to the parent front. The forward and backward substitutions follow the same tree in opposite directions.

\section{Numerical experiments}\label{sec:results}

\begin{figure}[t]
\centering
\includegraphics[height=0.50\linewidth]{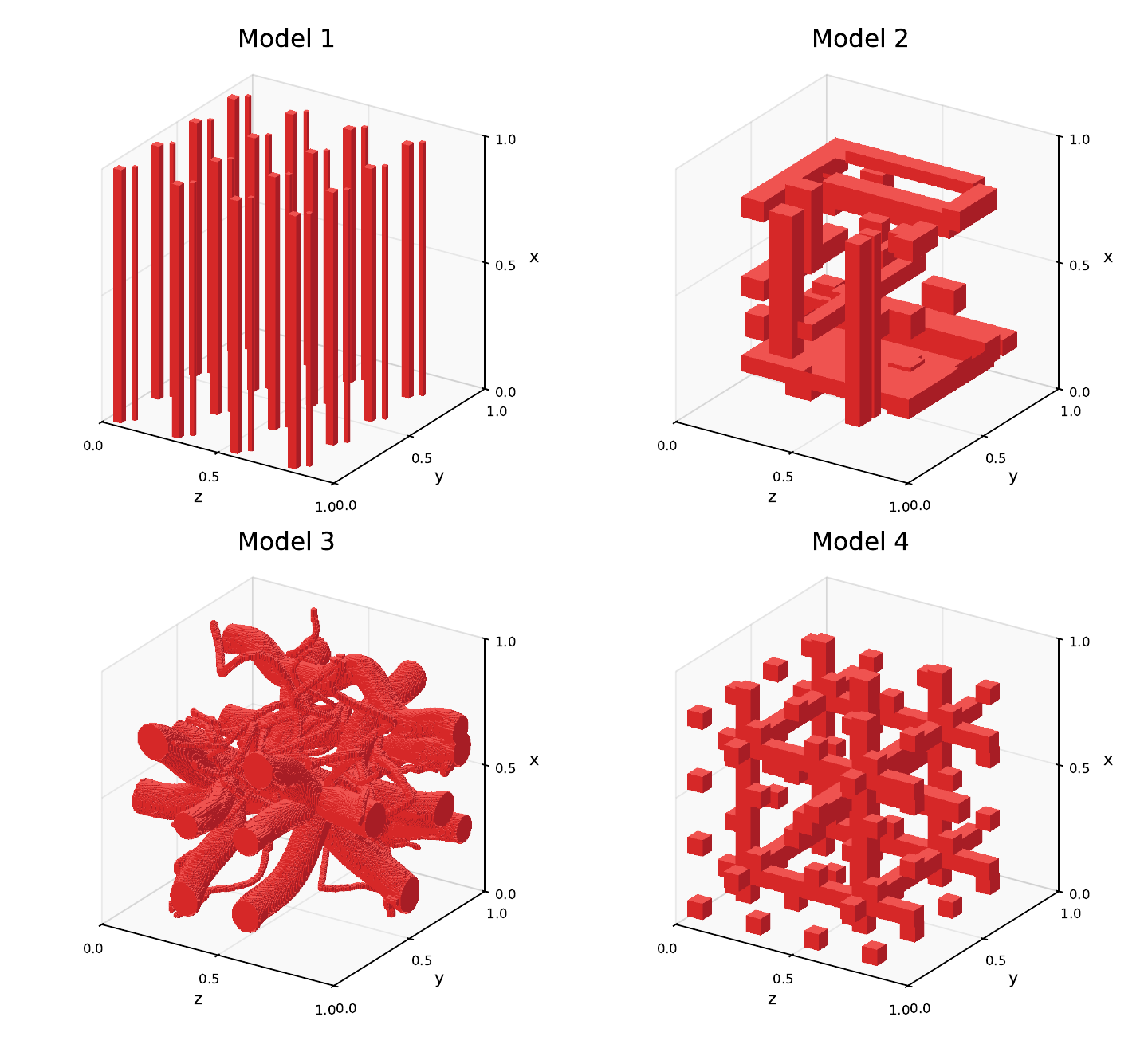}\hspace{0.04\linewidth}%
\includegraphics[height=0.42\linewidth]{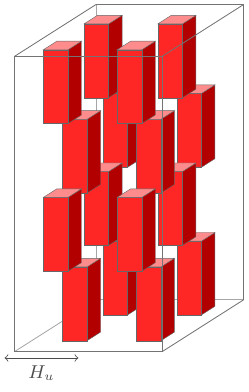}
\caption{Permeability fields of Models~1--4 (left) and of Models~5 and~6 (right), where $\kappa=\eta$ in the red region and $\kappa=1$ elsewhere. The resolutions shown are $64^3$ for Models~1, 2, and~4 and $256^3$ for Model~3; for Models~5 and~6, $2\times2$ units in the horizontal directions and four layers of units are shown.}
\label{fig:models}
\end{figure}

In this section, we present several numerical examples to demonstrate the performance of the proposed preconditioner. We first compare the directly constructed coarse space with the spectral one (Section~\ref{sec:robust}) and the proposed preconditioner with the GPU multigrid solvers of hypre and AmgX (Section~\ref{sec:hypre}), and then study large-scale problems (Section~\ref{sec:large}) and the strong scalability (Section~\ref{sec:perf}). The tests are based on six high-contrast permeability fields, which are depicted in Figure~\ref{fig:models}. All of them are binary, with $\kappa=\eta$ in the red region and $\kappa=1$ elsewhere, so that the influence of the contrast can be examined by varying $\eta$. Models~1, 2, and~4 are obtained by periodically repeating $64^3$ templates: a pair of long columns in Model~1, irregular blocks and bars in Model~2, and $64$ isolated cubic inclusions surrounded by a frame of intersecting bars in Model~4. Model~3 is a nonperiodic field of $12$ intersecting thick tubes and $12$ thinner curved channels of different widths, which are separated from the tubes by low-conductivity cells. On finer grids, the templates of Models~1, 2, and~4 are repeated over the whole domain, whereas every cell of Model~3 is refined uniformly.

Models~5 and~6 are the shifted-channel fields used in \cite{HeinleinEtAl2020} to assess robust coarse spaces of FETI-DP and BDDC methods. Each cubic unit of $H_u^3$ cells, with $H_u=24$ for Model~5 and $H_u=36$ for Model~6, contains one beam of width $H_u/3$ along the $z$-direction, and the beams in vertically adjacent units are shifted against each other by $H_u/6$ in both horizontal directions, so that every beam forms a zigzag channel through the whole domain; see Figure~\ref{fig:models} (right). The units are repeated over the domain as for Models~1, 2, and~4. The horizontal shifts of $4$ and $6$ cells, respectively, cause the beam boundaries to cut through coarse blocks for both choices of $H$.

In all tests, we solve \eqref{eq:pde} on the unit cube with $f=1$. The outer iteration starts from $u_0=0$ and is stopped as soon as the iterate $u_k$ satisfies
\begin{equation}\label{eq:stop}
\frac{\|b-Au_k\|_2}{\|b\|_2}\le10^{-6} ,
\end{equation}
that is, the stopping criterion is based on the true residual of \eqref{eq:system} rather than on the preconditioned residual. Each coarse block consists of $(H/h)^3$ fine cells with $H=8h$ or $H=16h$, and each final block consists of $4^3$ coarse blocks. We retain $q=12$ and $q=32$ eigenvectors in each final block for $H=8h$ and $H=16h$, respectively, and the inner iteration is stopped when its relative residual is below $\delta=0.05$. The fine-grid and coarse-grid smoothers are Chebyshev polynomials of degree four and two, respectively. These parameters are the same for all models, contrasts, and resolutions. The proposed preconditioner is implemented in CUDA. The code of Section~\ref{sec:gpu}, the permeability fields, and the scripts for the strong scaling tests are available at \url{https://doi.org/10.5281/zenodo.24735172} \cite{FuZhongZhong2026code}. In the two-grid tests, cuDSS \cite{cuDSS} factorizes the coarse matrix in double precision. For the three-grid preconditioner, we factorize $A_f$ with cuDSS at $512^3$ and with the multifrontal Cholesky method of Section~\ref{sec:gpu} at $1024^3$ and $2048^3$. All tests use 80~GB NVIDIA A100 GPUs on a single node, with four host threads for cuDSS. For our two- and three-grid methods on one, two, and four GPUs, we report the run with the median total time among three timed runs following one warm-up. Each run includes a new setup. On eight GPUs, we report a single run. For hypre and AmgX, we time one run after a warm-up. The setup time $T_{\rm setup}$ in seconds includes constructing the spaces, assembling the coarse matrices, and factorizing the coarsest matrix; $T_{\rm solve}$ denotes the wall time of the iterative solution; and ``Iter'' is the number of outer iterations.

\subsection{Robustness tests}\label{sec:robust}
We first investigate whether the directly constructed coarse space retains the robustness of the spectral coarse space. To this end, we apply the two-grid preconditioner \eqref{eq:2g} with $H=16h$ to the six models with a resolution of $256^3$ and vary the contrast from $10^2$ to $10^6$. For comparison, we also use the spectral coarse space with exactly the same number of basis functions in each coarse block. For $K_i=1$ we use the constant mode. Otherwise, we solve \eqref{eq:localeig} independently on the GPU by shift-and-invert subspace iteration. The results are shown in Table~\ref{tab:robust}.

\begin{table}[t]
\centering
\caption{Two-grid preconditioner with the directly constructed and the spectral coarse spaces for different contrasts, $256^3$, $H=16h$. $\bar K$ is the average number of basis functions per coarse block, which is the same for both spaces.}
\label{tab:robust}
\small
\begin{tabular}{@{}ccc ccc ccc@{}}
\toprule
 & & & \multicolumn{3}{c}{Direct} & \multicolumn{3}{c}{Spectral} \\
\cmidrule(lr){4-6}\cmidrule(lr){7-9}
Model & $\eta$ & $\bar K$ & $T_{\rm setup}$ & $T_{\rm solve}$ & Iter & $T_{\rm setup}$ & $T_{\rm solve}$ & Iter \\
\midrule
1 & $10^{2}$ & 3.0 & 0.045 & 0.100 & 37 & 1.260 & 0.129 & 35 \\
 & $10^{4}$ & 3.0 & 0.044 & 0.100 & 37 & 1.264 & 0.140 & 38 \\
 & $10^{6}$ & 3.0 & 0.044 & 0.103 & 38 & 1.262 & 0.140 & 38 \\
\midrule
2 & $10^{2}$ & 2.3 & 0.041 & 0.093 & 36 & 1.139 & 0.120 & 35 \\
 & $10^{4}$ & 2.3 & 0.040 & 0.099 & 38 & 1.135 & 0.133 & 39 \\
 & $10^{6}$ & 2.3 & 0.040 & 0.111 & 43 & 1.133 & 0.143 & 42 \\
\midrule
3 & $10^{2}$ & 1.5 & 0.035 & 0.106 & 42 & 1.066 & 0.123 & 38 \\
 & $10^{4}$ & 1.5 & 0.035 & 0.133 & 53 & 0.852 & 0.161 & 50 \\
 & $10^{6}$ & 1.5 & 0.036 & 0.146 & 58 & 0.849 & 0.170 & 53 \\
\midrule
4 & $10^{2}$ & 3.0 & 0.046 & 0.111 & 43 & 1.267 & 0.146 & 41 \\
 & $10^{4}$ & 3.0 & 0.046 & 0.127 & 49 & 1.272 & 0.168 & 47 \\
 & $10^{6}$ & 3.0 & 0.046 & 0.132 & 51 & 1.265 & 0.179 & 50 \\
\midrule
5 & $10^{2}$ & 2.2 & 0.042 & 0.122 & 45 & 1.270 & 0.116 & 34 \\
 & $10^{4}$ & 2.2 & 0.042 & 0.128 & 47 & 1.270 & 0.126 & 37 \\
 & $10^{6}$ & 2.2 & 0.042 & 0.127 & 47 & 1.267 & 0.126 & 37 \\
\midrule
6 & $10^{2}$ & 1.6 & 0.035 & 0.127 & 49 & 1.376 & 0.129 & 39 \\
 & $10^{4}$ & 1.6 & 0.036 & 0.138 & 53 & 1.378 & 0.142 & 43 \\
 & $10^{6}$ & 1.6 & 0.035 & 0.142 & 55 & 1.376 & 0.142 & 43 \\
\bottomrule
\end{tabular}
\end{table}

Table~\ref{tab:robust} shows that for Models~1--4, the two coarse spaces yield almost identical iteration numbers. For example, for Model~2 with $\eta=10^6$, the preconditioner requires $43$ iterations with the directly constructed space and $42$ iterations with the spectral space. For Models~1, 2, and~4, the iteration numbers only increase slightly as the contrast grows by four orders of magnitude. Among these four models, Model~3 shows the largest increase in two-grid iterations, from $42$ to $58$ with the directly constructed space and from $38$ to $53$ with the spectral space. For Models~5 and~6, the directly constructed space requires about $10$ iterations more than the spectral space, and this difference remains nearly constant as the contrast increases. It comes from the eigenvector above the spectral gap, which the spectral space contains in every coarse block with high-conductivity components (Remark~\ref{rem:background}): if this eigenvector is omitted, the spectral space requires $47$ and $56$ iterations for $\eta=10^6$, about as many as the directly constructed space. The directly constructed space thus captures the low-energy information that makes the spectral space robust, as predicted by Theorem~\ref{thm:2g}.

By avoiding the fine-grid eigenproblems, the direct construction reduces the setup time by a factor of about $24$ to $39$. The disjoint supports in \eqref{eq:direct} also simplify restriction and prolongation, since only one basis function contributes at each fine cell. The solve time per iteration is $2.5$--$2.7$~ms for the directly constructed space and $3.2$--$3.7$~ms for the spectral space. With the directly constructed space, the whole simulation with $1.7\times10^7$ unknowns takes only about $0.2$ seconds for all six models.

\subsection{Comparison with multigrid solvers}\label{sec:hypre}
We then compare the proposed preconditioner with the GPU multigrid solvers of hypre \cite{hypre,FalgoutEtAl2021} and AmgX \cite{NaumovEtAl2015}. From hypre, we use the semicoarsening multigrid solvers SMG \cite{Schaffer1998} and PFMG \cite{AshbyFalgout1996}, which are designed for problems on structured grids, and the algebraic multigrid solver BoomerAMG \cite{HensonYang2002}, which only requires the assembled matrix and is widely used for problems with heterogeneous coefficients on general grids. SMG and PFMG are used as preconditioners of the conjugate gradient method, and BoomerAMG is used with its default GPU setting and strength threshold $0.5$. From AmgX, we use the classical and the aggregation-based algebraic multigrid methods as preconditioners of the conjugate gradient method, with the configurations PCG\_CLASSICAL\_V\_JACOBI and PCG\_AGGREGATION\_JACOBI provided by the library. The tolerance $10^{-6}$ is used for all solvers, and the final iterates are checked by the criterion \eqref{eq:stop}. The results for the resolution $256^3$ are listed in Table~\ref{tab:hypre256}, where the two-grid preconditioner is used, and those for the resolution $512^3$ with $\eta=10^6$ are listed in Table~\ref{tab:hypre512}, where the three-grid preconditioner is used with both block sizes.

\begin{table}[t]
\centering
\caption{Total wall times (s) for $256^3$ unknowns. Parentheses give outer iterations for the two-grid method, preconditioner applications for hypre, and iterations reported by AmgX. The initial PFMG application brings the count to $301$ at the $300$-iteration limit. The symbols $(\dagger)$, $(*)$, and $(\ddagger)$ denote CG breakdown, failure to converge within $300$ iterations, and termination with a residual above the tolerance, respectively.}
\label{tab:hypre256}
\small
\setlength{\tabcolsep}{4pt}
\begin{tabular}{@{}cc cccc cc@{}}
\toprule
 & & & & & & \multicolumn{2}{c}{AmgX} \\
\cmidrule(lr){7-8}
Model & $\eta$ & Proposed & SMG & PFMG & BoomerAMG & Classical & Aggregation \\
\midrule
1 & $10^{2}$ & $0.14(37)$ & $2.98(7)$ & $0.17(14)$ & $2.84(19)$ & $1.14(78)$ & $2.04(83)$ \\
 & $10^{4}$ & $0.14(37)$ & $2.64(6)$ & $0.05(2^{\dagger})$ & $2.93(24)$ & $2.37(222)$ & $1.87(74)$ \\
 & $10^{6}$ & $0.15(38)$ & $2.65(6)$ & $0.05(2^{\dagger})$ & $2.95(26)$ & $2.53(240)$ & $2.40(100)$ \\
\midrule
2 & $10^{2}$ & $0.13(36)$ & $4.17(10)$ & $0.19(16)$ & $2.90(23)$ & $0.89(48)$ & $1.80(72)$ \\
 & $10^{4}$ & $0.14(38)$ & $13.00(33)$ & $1.68(168)$ & $3.02(29)$ & $1.21(86)$ & $6.58(300^{*})$ \\
 & $10^{6}$ & $0.15(43)$ & $30.53(79)$ & $3.00(301^{*})$ & $2.96(27^{\ddagger})$ & $1.53(124^{\ddagger})$ & $6.59(300^{*})$ \\
\midrule
3 & $10^{2}$ & $0.14(42)$ & $5.27(13)$ & $0.20(17)$ & $2.92(22)$ & $0.79(38)$ & $2.21(91)$ \\
 & $10^{4}$ & $0.17(53)$ & $22.72(59)$ & $0.84(83)$ & $3.02(27)$ & $0.85(45)$ & $3.80(167)$ \\
 & $10^{6}$ & $0.18(58)$ & $28.31(74)$ & $1.06(105)$ & $3.02(27)$ & $0.86(46)$ & $4.32(191)$ \\
\midrule
4 & $10^{2}$ & $0.16(43)$ & $3.84(9)$ & $0.18(15)$ & $2.85(23)$ & $1.59(133)$ & $1.74(69)$ \\
 & $10^{4}$ & $0.17(49)$ & $9.21(23)$ & $1.52(150)$ & $2.91(27)$ & $2.99(300^{*})$ & $6.46(293)$ \\
 & $10^{6}$ & $0.18(51)$ & $17.21(44)$ & $3.02(301^{*})$ & $2.93(27)$ & $2.99(300^{*})$ & $6.62(300^{*})$ \\
\midrule
5 & $10^{2}$ & $0.16(45)$ & $3.39(7)$ & $0.17(13)$ & $2.74(21)$ & $0.84(43)$ & $2.05(83)$ \\
 & $10^{4}$ & $0.17(47)$ & $3.36(7)$ & $0.26(22)$ & $2.78(23)$ & $0.91(51)$ & $2.32(96)$ \\
 & $10^{6}$ & $0.17(47)$ & $3.77(8)$ & $0.28(24)$ & $2.76(22)$ & $0.90(50)$ & $2.48(104)$ \\
\midrule
6 & $10^{2}$ & $0.16(49)$ & $2.99(6)$ & $0.18(14)$ & $2.77(22)$ & $0.80(39)$ & $2.03(83)$ \\
 & $10^{4}$ & $0.17(53)$ & $3.39(7)$ & $0.27(23)$ & $2.81(24)$ & $0.84(43)$ & $2.26(94)$ \\
 & $10^{6}$ & $0.18(55)$ & $3.73(8)$ & $0.28(24)$ & $2.79(23)$ & $0.83(42)$ & $2.35(98)$ \\
\bottomrule
\end{tabular}
\end{table}

\begin{table}[t]
\centering
\caption{Total wall times (s) for $512^3$ unknowns and $\eta=10^6$. Parentheses give outer iterations for the three-grid method and follow Table~\ref{tab:hypre256} for hypre and AmgX. OOM denotes insufficient GPU memory and $(*)$ denotes failure to converge within $300$ iterations or $120$ seconds. Other symbols are as in Table~\ref{tab:hypre256}.}
\label{tab:hypre512}
\small
\setlength{\tabcolsep}{2.3pt}
\begin{tabular}{@{}c cc ccc cc@{}}
\toprule
 & \multicolumn{2}{c}{Proposed} & & & & \multicolumn{2}{c}{AmgX} \\
\cmidrule(lr){2-3}\cmidrule(lr){7-8}
Model & $H=8h$ & $H=16h$ & SMG & PFMG & BoomerAMG & Classical & Aggregation \\
\midrule
1 & $0.73(27)$ & $0.88(41)$ & $8.23(6)$ & $0.29(2^{\dagger})$ & OOM & $22.97(300^{*})$ & $23.54(134)$ \\
2 & $0.75(31)$ & $0.88(44)$ & $121.34(99^{*})$ & $21.44(301^{*})$ & OOM & $22.99(300^{*})$ & $49.33(300^{*})$ \\
3 & $0.70(30)$ & $1.19(64)$ & $93.54(77)$ & $8.12(105)$ & OOM & $8.31(70)$ & $42.04(254)$ \\
4 & $0.82(33)$ & $1.16(56)$ & $81.23(66^{\ddagger})$ & $21.47(301^{*})$ & OOM & $22.85(300^{*})$ & $49.41(300^{*})$ \\
5 & $0.66(26)$ & $1.01(51)$ & $11.86(8)$ & $3.49(43)$ & OOM & $9.24(85)$ & $27.81(162)$ \\
6 & $0.82(33)$ & $1.11(60)$ & $11.85(8)$ & $3.27(40)$ & OOM & $8.11(67)$ & $28.70(168)$ \\
\bottomrule
\end{tabular}
\end{table}

Table~\ref{tab:hypre256} shows that PFMG loses robustness for high contrast: it breaks down for Model~1 and fails to converge for Models~2 and~4 when $\eta=10^6$. The number of SMG applications increases considerably with the contrast, for instance from $10$ to $79$ for Model~2, and the computational time increases accordingly. BoomerAMG is considerably more robust, but its setup is expensive, and its total time exceeds that of the proposed preconditioner by more than a factor of $10$ in all cases. The two AmgX preconditioners are not robust with respect to the contrast either. With the classical method, the iteration number for Model~1 increases from $78$ to $240$ as the contrast grows, and the iteration fails to converge for Model~4 with $\eta\ge10^4$; the aggregation-based method requires $69$ to $293$ iterations when it converges and fails for Models~2 and~4. Both are slower than the proposed preconditioner by at least a factor of four. For Models~5 and~6, whose beams are aligned with the grid axes and arranged periodically, the conjugate gradient method converges with $13$ to $24$ applications of PFMG, and its total time is comparable to that of the proposed preconditioner on this grid.

The advantage of the proposed preconditioner becomes more evident for the resolution $512^3$. As shown in Table~\ref{tab:hypre512}, BoomerAMG runs out of the GPU memory for all six models, SMG converges only for Models~1, 3, 5, and~6, PFMG only for Models~3, 5, and~6, and the classical and aggregation-based methods of AmgX only for Models~3, 5, and~6 and for Models~1, 3, 5, and~6, respectively, while the proposed three-grid preconditioner solves all problems within $1.2$ seconds. For Models~5 and~6, PFMG requires about $40$ applications. With $H=8h$, the proposed method is about four to five times faster than PFMG on these two models and at least eight times faster in all other comparisons in which hypre or AmgX converges. The memory requirements differ even more. On this grid, the proposed preconditioner occupies less than $8$~GiB of GPU memory, since the fine-grid matrix is never assembled, the basis functions are represented by the labels of the components, and the fine-grid smoother works in single precision. In comparison, PFMG and SMG occupy about $28$ and $68$~GiB, the two AmgX preconditioners about $40$ and $49$~GiB, respectively, and BoomerAMG exceeds the available $80$~GB.

\subsection{Large-scale tests}\label{sec:large}
Finally, we study the performance of the three-grid preconditioner for large-scale problems. We consider the resolution $1024^3$, which has more than one billion unknowns, on one GPU and the resolution $2048^3$, which has about $8.6$ billion unknowns, on eight GPUs, with the contrast fixed at $10^6$. In Table~\ref{tab:large}, $T_{\rm basis}$ denotes the time for constructing the multiscale spaces, which is included in $T_{\rm setup}$ and was not timed separately, and ``Inner'' denotes the total number of inner iterations.

\begin{table}[t]
\centering
\caption{Large-scale tests of the three-grid preconditioner with $\eta=10^6$. The $1024^3$ problems are solved on one GPU and the $2048^3$ problems on eight GPUs. Total times are computed before rounding. The last column gives the numbers of outer and inner iterations in the format Iter(Inner).}
\label{tab:large}
\small
\begin{tabular}{@{}cccc cccc c@{}}
\toprule
Model & $H$ & Grid & GPUs & $T_{\rm basis}$ & $T_{\rm setup}$ & $T_{\rm solve}$ & Total & Iter(Inner) \\
\midrule
1 & $8h$ & $1024^3$ & 1 &  & 1.26 & 4.08 & 5.34 & 28(100) \\
 &  & $2048^3$ & 8 &  & 5.58 & 5.54 & 11.12 & 28(102) \\
 & $16h$ & $1024^3$ & 1 &  & 0.70 & 5.37 & 6.07 & 42(129) \\
 &  & $2048^3$ & 8 &  & 3.36 & 6.34 & 9.70 & 42(128) \\
\midrule
2 & $8h$ & $1024^3$ & 1 &  & 1.30 & 4.53 & 5.83 & 33(78) \\
 &  & $2048^3$ & 8 &  & 5.50 & 6.71 & 12.21 & 36(108) \\
 & $16h$ & $1024^3$ & 1 &  & 0.62 & 5.78 & 6.39 & 46(93) \\
 &  & $2048^3$ & 8 &  & 3.30 & 7.31 & 10.61 & 51(104) \\
\midrule
3 & $8h$ & $1024^3$ & 1 &  & 1.15 & 4.01 & 5.16 & 30(60) \\
 &  & $2048^3$ & 8 &  & 4.76 & 4.82 & 9.58 & 30(54) \\
 & $16h$ & $1024^3$ & 1 &  & 0.45 & 6.26 & 6.72 & 51(54) \\
 &  & $2048^3$ & 8 &  & 2.55 & 7.11 & 9.66 & 53(54) \\
\midrule
4 & $8h$ & $1024^3$ & 1 &  & 1.23 & 4.67 & 5.90 & 33(97) \\
 &  & $2048^3$ & 8 &  & 5.29 & 7.24 & 12.54 & 36(136) \\
 & $16h$ & $1024^3$ & 1 &  & 0.69 & 7.43 & 8.12 & 58(160) \\
 &  & $2048^3$ & 8 &  & 3.84 & 9.29 & 13.14 & 62(171) \\
\midrule
5 & $8h$ & $1024^3$ & 1 &  & 1.34 & 3.65 & 4.99 & 27(53) \\
 &  & $2048^3$ & 8 &  & 5.44 & 4.65 & 10.08 & 28(55) \\
 & $16h$ & $1024^3$ & 1 &  & 0.58 & 6.25 & 6.83 & 50(93) \\
 &  & $2048^3$ & 8 &  & 3.25 & 7.52 & 10.77 & 53(102) \\
\midrule
6 & $8h$ & $1024^3$ & 1 &  & 1.29 & 4.45 & 5.73 & 33(65) \\
 &  & $2048^3$ & 8 &  & 5.48 & 5.64 & 11.13 & 34(68) \\
 & $16h$ & $1024^3$ & 1 &  & 0.46 & 7.28 & 7.74 & 59(73) \\
 &  & $2048^3$ & 8 &  & 3.01 & 8.27 & 11.28 & 61(74) \\
\bottomrule
\end{tabular}
\end{table}

We can see from Table~\ref{tab:large} that the proposed preconditioner is robust with respect to the problem size. For example, for Model~1 with $H=8h$, the numbers of outer iterations are $27$, $28$, and $28$ for the resolutions $512^3$, $1024^3$, and $2048^3$, respectively, and similar behavior is observed for the other models. The problems with more than one billion unknowns are solved on a single GPU within $8.2$ seconds, and the problems with $8.6$ billion unknowns are solved on eight GPUs within $13.14$ seconds.

A problem with more than one billion unknowns fits on a single GPU because the proposed preconditioner is economical in memory: the $1024^3$ runs occupy less than $60$~GiB, that is, about $60$ bytes per unknown. Since the memory of the hypre and AmgX solvers also grows in proportion to the number of unknowns, the figures reported in Section~\ref{sec:hypre} imply that none of them can treat a problem of this size on one GPU.

Since the number of unknowns per GPU is the same for the two resolutions, Table~\ref{tab:large} also reflects the weak scalability of the solve stage. From one to eight GPUs, the solve time per outer iteration of Models~1--6 increases by a factor of $1.09$ to $1.18$ for $H=16h$ and of $1.20$ to $1.42$ for $H=8h$, which corresponds to weak parallel efficiencies of the solve stage of $85\%$--$92\%$ and $70\%$--$83\%$, respectively. The difference between the two block sizes reflects the cost of the distributed final-grid solves, whose dimension for $H=8h$ is three times that for $H=16h$.

The setup times confirm that the construction of the multiscale spaces is no longer a bottleneck. For the resolution $2048^3$, the numerical factorization of the final matrix accounts for about $4.19$ of the $5.34$ seconds of setup for $H=8h$ and $2.35$ of the $3.22$ seconds for $H=16h$, averaged over the six models. Since the dimension of the final matrix decreases as $H$ increases, the choice $H=16h$ leads to a cheaper setup. On eight GPUs, this saving outweighs the longer solve time for Models~1 and~2, whereas $H=8h$ gives shorter total times for Models~3--6. On one GPU, where the final matrix is small for both choices, $H=8h$ is faster because of its smaller iteration numbers. Altogether, the inexpensive construction of the multiscale spaces and the three-grid structure make it possible to solve high-contrast problems with billions of unknowns within seconds on GPUs.

\subsection{Strong scalability}\label{sec:perf}
Table~\ref{tab:strong} shows the strong scaling of the three-grid preconditioner for all six models at $1024^3$. The one-GPU times are those of Table~\ref{tab:large}. The numbers of outer and inner iterations are independent of the number of GPUs. For a single right-hand side, both the setup and the solve contribute to the time to solution. When the permeability field is fixed, the same preconditioner can be applied to successive right-hand sides. We therefore measure the parallel efficiencies of the solve stage and of the full computation on $p$ GPUs by
\[
 E_{\rm solve}(p)=\frac{T_{\rm solve}(1)}{p\,T_{\rm solve}(p)},
 \qquad
 E_{\rm total}(p)=\frac{T_{\rm total}(1)}{p\,T_{\rm total}(p)},
\]
where $T_{\rm total}(p)=T_{\rm setup}(p)+T_{\rm solve}(p)$.

\begin{table}[t]
\centering
\caption{Strong scaling of the three-grid preconditioner for $1024^3$ unknowns and $\eta=10^6$. The efficiencies $E_{\rm solve}$ and $E_{\rm total}$ are relative to one GPU and are computed before rounding the times.}
\label{tab:strong}
\small
\setlength{\tabcolsep}{5.5pt}
\begin{tabular}{@{}ccccccccc@{}}
\toprule
Model & $H$ & Iter(Inner) & GPUs & $T_{\rm setup}$ & $T_{\rm solve}$ & Total & $E_{\rm solve}$ & $E_{\rm total}$ \\
\midrule
1 & $8h$ & 28(100) & 1 & 1.26 & 4.08 & 5.34 & 100\% & 100\% \\
 &  &  & 2 & 0.81 & 2.11 & 2.91 & 96.9\% & 91.6\% \\
 &  &  & 4 & 0.67 & 1.15 & 1.82 & 88.3\% & 73.3\% \\
\addlinespace[2pt]
 & $16h$ & 42(129) & 1 & 0.70 & 5.37 & 6.07 & 100\% & 100\% \\
 &  &  & 2 & 0.46 & 2.78 & 3.24 & 96.8\% & 93.8\% \\
 &  &  & 4 & 0.42 & 1.49 & 1.91 & 90.3\% & 79.6\% \\
\midrule
2 & $8h$ & 33(78) & 1 & 1.30 & 4.53 & 5.83 & 100\% & 100\% \\
 &  &  & 2 & 0.83 & 2.34 & 3.17 & 97.0\% & 92.1\% \\
 &  &  & 4 & 0.67 & 1.26 & 1.92 & 90.0\% & 75.8\% \\
\addlinespace[2pt]
 & $16h$ & 46(93) & 1 & 0.62 & 5.78 & 6.39 & 100\% & 100\% \\
 &  &  & 2 & 0.41 & 2.98 & 3.39 & 96.9\% & 94.4\% \\
 &  &  & 4 & 0.40 & 1.57 & 1.98 & 91.7\% & 80.9\% \\
\midrule
3 & $8h$ & 30(60) & 1 & 1.15 & 4.01 & 5.16 & 100\% & 100\% \\
 &  &  & 2 & 0.66 & 2.07 & 2.73 & 96.7\% & 94.4\% \\
 &  &  & 4 & 0.61 & 1.11 & 1.72 & 90.4\% & 74.8\% \\
\addlinespace[2pt]
 & $16h$ & 51(54) & 1 & 0.45 & 6.26 & 6.72 & 100\% & 100\% \\
 &  &  & 2 & 0.26 & 3.22 & 3.48 & 97.3\% & 96.6\% \\
 &  &  & 4 & 0.32 & 1.69 & 2.00 & 92.9\% & 83.9\% \\
\midrule
4 & $8h$ & 33(97) & 1 & 1.23 & 4.67 & 5.90 & 100\% & 100\% \\
 &  &  & 2 & 0.80 & 2.41 & 3.21 & 96.8\% & 91.9\% \\
 &  &  & 4 & 0.65 & 1.31 & 1.96 & 89.2\% & 75.2\% \\
\addlinespace[2pt]
 & $16h$ & 58(160) & 1 & 0.69 & 7.43 & 8.12 & 100\% & 100\% \\
 &  &  & 2 & 0.49 & 3.82 & 4.31 & 97.2\% & 94.1\% \\
 &  &  & 4 & 0.46 & 2.04 & 2.50 & 91.1\% & 81.2\% \\
\midrule
5 & $8h$ & 27(53) & 1 & 1.34 & 3.65 & 4.99 & 100\% & 100\% \\
 &  &  & 2 & 0.86 & 1.88 & 2.74 & 97.2\% & 91.2\% \\
 &  &  & 4 & 0.69 & 1.01 & 1.70 & 90.8\% & 73.5\% \\
\addlinespace[2pt]
 & $16h$ & 50(93) & 1 & 0.58 & 6.25 & 6.83 & 100\% & 100\% \\
 &  &  & 2 & 0.40 & 3.21 & 3.62 & 97.2\% & 94.5\% \\
 &  &  & 4 & 0.40 & 1.70 & 2.10 & 92.1\% & 81.4\% \\
\midrule
6 & $8h$ & 33(65) & 1 & 1.29 & 4.45 & 5.73 & 100\% & 100\% \\
 &  &  & 2 & 0.80 & 2.29 & 3.09 & 97.1\% & 92.7\% \\
 &  &  & 4 & 0.67 & 1.23 & 1.89 & 90.7\% & 75.7\% \\
\addlinespace[2pt]
 & $16h$ & 59(73) & 1 & 0.46 & 7.28 & 7.74 & 100\% & 100\% \\
 &  &  & 2 & 0.30 & 3.73 & 4.03 & 97.5\% & 96.0\% \\
 &  &  & 4 & 0.36 & 1.96 & 2.31 & 93.0\% & 83.7\% \\
\bottomrule
\end{tabular}
\end{table}

On two GPUs, the solve efficiency ranges from $96.7\%$ to $97.5\%$ over all six models and both block sizes. On four GPUs, it ranges from $88.3\%$ to $90.8\%$ for $H=8h$ and from $90.3\%$ to $93.0\%$ for $H=16h$. The smaller final system for $H=16h$ reduces the cost of the distributed triangular solves, consistent with the weak scaling in Section~\ref{sec:large}.

The setup time decreases more slowly than the solve time. From one to four GPUs, the mean setup time decreases from $1.26$ to $0.66$ seconds for $H=8h$ and from $0.58$ to $0.39$ seconds for $H=16h$. The corresponding parallel efficiencies for the total time range from $73.3\%$ to $75.8\%$ and from $79.6\%$ to $83.9\%$, respectively.

\newpage
Although $H=16h$ generally gives higher parallel efficiencies, $H=8h$ requires fewer outer iterations and gives shorter total times for all six models on one, two, and four GPUs. On four GPUs, the mean total time is $1.84$ seconds for $H=8h$ and $2.13$ seconds for $H=16h$. When several right-hand sides share the same permeability field, the setup cost is incurred only once, and the overall efficiency approaches that of the solve stage as the number of right-hand sides increases.

\section{Conclusions}\label{sec:conclusion}
We have presented a three-grid multiscale preconditioner for high-contrast flow problems whose construction and application can run entirely on GPUs. Its coarse space is constructed directly from the connected high-conductivity components of each coarse block, which reproduces the low-energy structure of local spectral spaces without solving any local problem, and its final space is obtained from small local spectral problems posed on the coarse space and complemented by a local spectral correction. We have proved that, with this coarse space, the condition number of the two-grid preconditioner is bounded independently of the contrast and that this robustness carries over to the three-grid preconditioner. Compared with a spectral coarse space of the same dimension, the construction reduces the setup cost significantly, and the matrix-free, mixed-precision implementation keeps the memory footprint at about $60$ bytes per unknown. For six three-dimensional high-contrast fields, the preconditioner converges in a number of iterations that is nearly independent of the contrast and of the problem size, solves problems with $1024^3$ unknowns on one GPU within $8.2$ seconds and with $2048^3$ unknowns on eight GPUs within $13.14$ seconds, and is considerably faster than the GPU multigrid solvers of hypre and AmgX. Natural extensions concern multiphase flow problems, in which the coarse spaces are reused over many time steps, and computations on several nodes.

\section*{Acknowledgments}
Generative AI tools were used to assist with the implementation of the code, the theoretical proofs, and the writing of this paper. The authors have reviewed all content produced with these tools and take full responsibility for the content of this paper.

\bibliographystyle{siamplain}
\bibliography{eig2g-refs}

@article{AarnesHou2002,
  author  = {J. Aarnes and T. Y. Hou},
  title   = {Multiscale domain decomposition methods for elliptic problems with high aspect ratios},
  journal = {Acta Math. Appl. Sin.},
  volume  = {18},
  year    = {2002},
  pages   = {63--76}
}

@article{AdamsBrezinaHuTuminaro2003,
  author  = {M. Adams and M. Brezina and J. Hu and R. Tuminaro},
  title   = {Parallel multigrid smoothing: polynomial versus {G}auss--{S}eidel},
  journal = {J. Comput. Phys.},
  volume  = {188},
  year    = {2003},
  pages   = {593--610}
}

@article{MUMPS2001,
  author  = {P. R. Amestoy and I. S. Duff and J.-Y. L'Excellent and J. Koster},
  title   = {A fully asynchronous multifrontal solver using distributed dynamic scheduling},
  journal = {SIAM J. Matrix Anal. Appl.},
  volume  = {23},
  year    = {2001},
  pages   = {15--41}
}

@article{ArbogastWheelerYotov1997,
  author  = {T. Arbogast and M. F. Wheeler and I. Yotov},
  title   = {Mixed finite elements for elliptic problems with tensor coefficients as cell-centered finite differences},
  journal = {SIAM J. Numer. Anal.},
  volume  = {34},
  year    = {1997},
  pages   = {828--852}
}

@article{AshbyFalgout1996,
  author  = {S. F. Ashby and R. D. Falgout},
  title   = {A parallel multigrid preconditioned conjugate gradient algorithm for groundwater flow simulations},
  journal = {Nucl. Sci. Eng.},
  volume  = {124},
  year    = {1996},
  pages   = {145--159}
}

@article{BastianEtAl2022,
  author  = {P. Bastian and R. Scheichl and L. Seelinger and A. Strehlow},
  title   = {Multilevel spectral domain decomposition},
  journal = {SIAM J. Sci. Comput.},
  volume  = {45},
  year    = {2023},
  pages   = {S1--S26}
}

@article{BellDaltonOlson2012,
  author  = {N. Bell and S. Dalton and L. N. Olson},
  title   = {Exposing fine-grained parallelism in algebraic multigrid methods},
  journal = {SIAM J. Sci. Comput.},
  volume  = {34},
  year    = {2012},
  pages   = {C123--C152}
}

@article{ChanElsheikh2018,
  author  = {S. Chan and A. H. Elsheikh},
  title   = {A machine learning approach for efficient uncertainty quantification using multiscale methods},
  journal = {J. Comput. Phys.},
  volume  = {354},
  year    = {2018},
  pages   = {493--511}
}

@article{ChenChungHeSun2020,
  author  = {J. Chen and E. T. Chung and Z. He and S. Sun},
  title   = {Generalized multiscale approximation of mixed finite elements with velocity elimination for subsurface flow},
  journal = {J. Comput. Phys.},
  volume  = {404},
  year    = {2020},
  pages   = {109133}
}

@article{AlDaasEtAl2021,
  author  = {H. {Al Daas} and L. Grigori and P. Jolivet and P.-H. Tournier},
  title   = {A multilevel {S}chwarz preconditioner based on a hierarchy of robust coarse spaces},
  journal = {SIAM J. Sci. Comput.},
  volume  = {43},
  year    = {2021},
  pages   = {A1907--A1928}
}

@article{DoleanNatafScheichlSpillane2012,
  author  = {V. Dolean and F. Nataf and R. Scheichl and N. Spillane},
  title   = {Analysis of a two-level {S}chwarz method with coarse spaces based on local {D}irichlet-to-{N}eumann maps},
  journal = {Comput. Methods Appl. Math.},
  volume  = {12},
  year    = {2012},
  pages   = {391--414}
}

@article{DryjaSarkisWidlund1996,
  author  = {M. Dryja and M. V. Sarkis and O. B. Widlund},
  title   = {Multilevel {S}chwarz methods for elliptic problems with discontinuous coefficients in three dimensions},
  journal = {Numer. Math.},
  volume  = {72},
  year    = {1996},
  pages   = {313--348}
}

@article{EfendievGalvisHou2013,
  author  = {Y. Efendiev and J. Galvis and T. Y. Hou},
  title   = {Generalized multiscale finite element methods ({GMsFEM})},
  journal = {J. Comput. Phys.},
  volume  = {251},
  year    = {2013},
  pages   = {116--135}
}

@article{EfendievGalvisLazarovWillems2012,
  author  = {Y. Efendiev and J. Galvis and R. Lazarov and J. Willems},
  title   = {Robust domain decomposition preconditioners for abstract symmetric positive definite bilinear forms},
  journal = {ESAIM Math. Model. Numer. Anal.},
  volume  = {46},
  year    = {2012},
  pages   = {1175--1199}
}

@incollection{EfendievGalvisVassilevski2011,
  author    = {Y. Efendiev and J. Galvis and P. S. Vassilevski},
  title     = {Spectral element agglomerate algebraic multigrid methods for elliptic problems with high-contrast coefficients},
  booktitle = {Domain Decomposition Methods in Science and Engineering XIX},
  series    = {Lect. Notes Comput. Sci. Eng.},
  volume    = {78},
  publisher = {Springer},
  address   = {Berlin},
  year      = {2011},
  pages     = {407--414}
}

@article{FalgoutEtAl2021,
  author  = {R. D. Falgout and R. Li and B. Sj{\"o}green and L. Wang and U. M. Yang},
  title   = {Porting hypre to heterogeneous computer architectures: strategies and experiences},
  journal = {Parallel Comput.},
  volume  = {108},
  year    = {2021},
  pages   = {102840}
}

@article{FalgoutVassilevskiZikatanov2005,
  author  = {R. D. Falgout and P. S. Vassilevski and L. T. Zikatanov},
  title   = {On two-grid convergence estimates},
  journal = {Numer. Linear Algebra Appl.},
  volume  = {12},
  year    = {2005},
  pages   = {471--494}
}

@incollection{hypre,
  author    = {R. D. Falgout and U. M. Yang},
  title     = {hypre: a library of high performance preconditioners},
  booktitle = {Computational Science -- {ICCS} 2002},
  series    = {Lecture Notes in Comput. Sci.},
  volume    = {2331},
  publisher = {Springer},
  address   = {Berlin},
  year      = {2002},
  pages     = {632--641}
}

@article{FuChungZhao2024,
  author  = {S. Fu and E. T. Chung and L. Zhao},
  title   = {An efficient multiscale preconditioner for large-scale highly heterogeneous flow},
  journal = {SIAM J. Sci. Comput.},
  volume  = {46},
  year    = {2024},
  pages   = {S352--S377}
}

@article{GalvisEfendiev2010,
  author  = {J. Galvis and Y. Efendiev},
  title   = {Domain decomposition preconditioners for multiscale flows in high-contrast media},
  journal = {Multiscale Model. Simul.},
  volume  = {8},
  year    = {2010},
  pages   = {1461--1483}
}

@article{GalvisEfendiev2010b,
  author  = {J. Galvis and Y. Efendiev},
  title   = {Domain decomposition preconditioners for multiscale flows in high contrast media: reduced dimension coarse spaces},
  journal = {Multiscale Model. Simul.},
  volume  = {8},
  year    = {2010},
  pages   = {1621--1644}
}

@article{GrahamLechnerScheichl2007,
  author  = {I. G. Graham and P. O. Lechner and R. Scheichl},
  title   = {Domain decomposition for multiscale {PDE}s},
  journal = {Numer. Math.},
  volume  = {106},
  year    = {2007},
  pages   = {589--626}
}

@article{GrahamScheichl2007,
  author  = {I. G. Graham and R. Scheichl},
  title   = {Robust domain decomposition algorithms for multiscale {PDE}s},
  journal = {Numer. Methods Partial Differential Equations},
  volume  = {23},
  year    = {2007},
  pages   = {859--878}
}

@inproceedings{GreenfeldEtAl2019,
  author    = {D. Greenfeld and M. Galun and R. Basri and I. Yavneh and R. Kimmel},
  title     = {Learning to optimize multigrid {PDE} solvers},
  booktitle = {Proceedings of the 36th International Conference on Machine Learning},
  series    = {PMLR},
  volume    = {97},
  year      = {2019},
  pages     = {2415--2423}
}

@article{HeinleinKlawonnKnepperRheinbach2019,
  author  = {A. Heinlein and A. Klawonn and J. Knepper and O. Rheinbach},
  title   = {Adaptive {GDSW} coarse spaces for overlapping {S}chwarz methods in three dimensions},
  journal = {SIAM J. Sci. Comput.},
  volume  = {41},
  year    = {2019},
  pages   = {A3045--A3072}
}

@article{HensonYang2002,
  author  = {V. E. Henson and U. M. Yang},
  title   = {{BoomerAMG}: a parallel algebraic multigrid solver and preconditioner},
  journal = {Appl. Numer. Math.},
  volume  = {41},
  year    = {2002},
  pages   = {155--177}
}

@article{KalchevEtAl2016,
  author  = {D. Z. Kalchev and C. S. Lee and U. Villa and Y. Efendiev and P. S. Vassilevski},
  title   = {Upscaling of mixed finite element discretization problems by the spectral {AMGe} method},
  journal = {SIAM J. Sci. Comput.},
  volume  = {38},
  year    = {2016},
  pages   = {A2912--A2933}
}

@misc{KatrutsaDaulbaevOseledets2017,
  author       = {A. Katrutsa and T. Daulbaev and I. Oseledets},
  title        = {Deep multigrid: learning prolongation and restriction matrices},
  howpublished = {arXiv:1711.03825},
  year         = {2017}
}

@article{KimChungWang2017,
  author  = {H. H. Kim and E. T. Chung and J. Wang},
  title   = {{BDDC} and {FETI-DP} preconditioners with adaptive coarse spaces for three-dimensional elliptic problems with oscillatory and high contrast coefficients},
  journal = {J. Comput. Phys.},
  volume  = {349},
  year    = {2017},
  pages   = {191--214}
}

@article{KlawonnRadtkeRheinbach2015,
  author  = {A. Klawonn and P. Radtke and O. Rheinbach},
  title   = {{FETI-DP} methods with an adaptive coarse space},
  journal = {SIAM J. Numer. Anal.},
  volume  = {53},
  year    = {2015},
  pages   = {297--320}
}

@article{LiuFuZhouYeChung2026,
  author  = {Y. Liu and S. Fu and Y. Zhou and C. Ye and E. T. Chung},
  title   = {Approximating generalized multiscale coarse spaces with application in high-contrast {D}arcy flow problems},
  journal = {J. Comput. Phys.},
  volume  = {560},
  year    = {2026},
  pages   = {114950}
}

@article{LuEtAl2021DeepONet,
  author  = {L. Lu and P. Jin and G. Pang and Z. Zhang and G. E. Karniadakis},
  title   = {Learning nonlinear operators via {DeepONet} based on the universal approximation theorem of operators},
  journal = {Nat. Mach. Intell.},
  volume  = {3},
  year    = {2021},
  pages   = {218--229}
}

@article{LuEtAl2021DeepXDE,
  author  = {L. Lu and X. Meng and Z. Mao and G. E. Karniadakis},
  title   = {{DeepXDE}: a deep learning library for solving differential equations},
  journal = {SIAM Rev.},
  volume  = {63},
  year    = {2021},
  pages   = {208--228}
}

@inproceedings{LuzEtAl2020,
  author    = {I. Luz and M. Galun and H. Maron and R. Basri and I. Yavneh},
  title     = {Learning algebraic multigrid using graph neural networks},
  booktitle = {Proceedings of the 37th International Conference on Machine Learning},
  series    = {PMLR},
  volume    = {119},
  year      = {2020},
  pages     = {6489--6499}
}

@article{MandelSousedik2007,
  author  = {J. Mandel and B. Soused{\'\i}k},
  title   = {Adaptive selection of face coarse degrees of freedom in the {BDDC} and the {FETI-DP} iterative substructuring methods},
  journal = {Comput. Methods Appl. Mech. Engrg.},
  volume  = {196},
  year    = {2007},
  pages   = {1389--1399}
}

@article{ManeaSewallTchelepi2016,
  author  = {A. M. Manea and J. Sewall and H. A. Tchelepi},
  title   = {Parallel multiscale linear solver for highly detailed reservoir models},
  journal = {SPE J.},
  volume  = {21},
  year    = {2016},
  pages   = {2062--2078}
}

@article{NatafXiangDoleanSpillane2011,
  author  = {F. Nataf and H. Xiang and V. Dolean and N. Spillane},
  title   = {A coarse space construction based on local {D}irichlet-to-{N}eumann maps},
  journal = {SIAM J. Sci. Comput.},
  volume  = {33},
  year    = {2011},
  pages   = {1623--1642}
}

@article{NaumovEtAl2015,
  author  = {M. Naumov and M. Arsaev and P. Castonguay and J. Cohen and J. Demouth and J. Eaton and S. Layton and N. Markovskiy and I. Reguly and N. Sakharnykh and V. Sellappan and R. Strzodka},
  title   = {{AmgX}: a library for {GPU} accelerated algebraic multigrid and preconditioned iterative methods},
  journal = {SIAM J. Sci. Comput.},
  volume  = {37},
  year    = {2015},
  pages   = {S602--S626}
}

@article{Notay2000,
  author  = {Y. Notay},
  title   = {Flexible conjugate gradients},
  journal = {SIAM J. Sci. Comput.},
  volume  = {22},
  year    = {2000},
  pages   = {1444--1460}
}

@article{Notay2007,
  author  = {Y. Notay},
  title   = {Convergence analysis of perturbed two-grid and multigrid methods},
  journal = {SIAM J. Numer. Anal.},
  volume  = {45},
  year    = {2007},
  pages   = {1035--1044}
}

@misc{FuZhongZhong2026code,
  author       = {W. Zhong and S. Fu and X. Zhong},
  title        = {Code and data for: {A} massively parallel three-grid multiscale preconditioner on {GPUs} for high-contrast flow problems},
  howpublished = {Zenodo, \url{https://doi.org/10.5281/zenodo.24735172}},
  year         = {2026}
}

@misc{cuDSS,
  author       = {{NVIDIA Corporation}},
  title        = {{cuDSS}: {GPU}-accelerated direct sparse solver library},
  howpublished = {\url{https://developer.nvidia.com/cudss}}
}

@misc{PadmanabhaZabaras2021,
  author       = {G. A. Padmanabha and N. Zabaras},
  title        = {A {B}ayesian multiscale deep learning framework for flows in random media},
  howpublished = {arXiv:2103.09056},
  year         = {2021}
}

@article{RaissiPerdikarisKarniadakis2019,
  author  = {M. Raissi and P. Perdikaris and G. E. Karniadakis},
  title   = {Physics-informed neural networks: a deep learning framework for solving forward and inverse problems involving nonlinear partial differential equations},
  journal = {J. Comput. Phys.},
  volume  = {378},
  year    = {2019},
  pages   = {686--707}
}

@book{Saad2003,
  author    = {Y. Saad},
  title     = {Iterative Methods for Sparse Linear Systems},
  edition   = {2nd},
  publisher = {SIAM},
  address   = {Philadelphia},
  year      = {2003}
}

@article{Sarkis1997,
  author  = {M. Sarkis},
  title   = {Nonstandard coarse spaces and {S}chwarz methods for elliptic problems with discontinuous coefficients using non-conforming elements},
  journal = {Numer. Math.},
  volume  = {77},
  year    = {1997},
  pages   = {383--406}
}

@article{Schaffer1998,
  author  = {S. Schaffer},
  title   = {A semicoarsening multigrid method for elliptic partial differential equations with highly discontinuous and anisotropic coefficients},
  journal = {SIAM J. Sci. Comput.},
  volume  = {20},
  year    = {1998},
  pages   = {228--242}
}

@article{SpillaneEtAl2014,
  author  = {N. Spillane and V. Dolean and P. Hauret and F. Nataf and C. Pechstein and R. Scheichl},
  title   = {Abstract robust coarse spaces for systems of {PDE}s via generalized eigenproblems in the overlaps},
  journal = {Numer. Math.},
  volume  = {126},
  year    = {2014},
  pages   = {741--770}
}

@article{WangEtAl2019,
  author  = {M. Wang and S. W. Cheung and E. T. Chung and Y. Efendiev and W. T. Leung and Y. Wang},
  title   = {Prediction of discretization of {GMsFEM} using deep learning},
  journal = {Mathematics},
  volume  = {7},
  year    = {2019},
  pages   = {412}
}

@article{WangEtAl2020,
  author  = {M. Wang and S. W. Cheung and W. T. Leung and E. T. Chung and Y. Efendiev and M. Wheeler},
  title   = {Reduced-order deep learning for flow dynamics. {T}he interplay between deep learning and model reduction},
  journal = {J. Comput. Phys.},
  volume  = {401},
  year    = {2020},
  pages   = {108939}
}

@article{WangHajibeygiTchelepi2014,
  author  = {Y. Wang and H. Hajibeygi and H. A. Tchelepi},
  title   = {Algebraic multiscale solver for flow in heterogeneous porous media},
  journal = {J. Comput. Phys.},
  volume  = {259},
  year    = {2014},
  pages   = {284--303}
}

@article{XuZikatanov2017,
  author  = {J. Xu and L. Zikatanov},
  title   = {Algebraic multigrid methods},
  journal = {Acta Numer.},
  volume  = {26},
  year    = {2017},
  pages   = {591--721}
}

@article{XuZhang2022,
  author  = {X. Xu and C.-S. Zhang},
  title   = {Convergence analysis of inexact two-grid methods: {A} theoretical framework},
  journal = {SIAM J. Numer. Anal.},
  volume  = {60},
  year    = {2022},
  pages   = {133--156}
}

@article{YeFuChungHuang2024,
  author  = {C. Ye and S. Fu and E. T. Chung and J. Huang},
  title   = {A robust two-level overlapping preconditioner for {D}arcy flow in high-contrast media},
  journal = {SIAM J. Sci. Comput.},
  volume  = {46},
  year    = {2024},
  pages   = {A3151--A3176}
}

@article{YeFuChungHuang2025,
  author  = {C. Ye and S. Fu and E. T. Chung and J. Huang},
  title   = {A highly parallelized multiscale preconditioner for {D}arcy flow in high-contrast media},
  journal = {J. Comput. Phys.},
  volume  = {522},
  year    = {2025},
  pages   = {113603}
}

@article{HeinleinEtAl2020,
  author  = {A. Heinlein and A. Klawonn and M. Lanser and J. Weber},
  title   = {A frugal {FETI-DP} and {BDDC} coarse space for heterogeneous problems},
  journal = {Electron. Trans. Numer. Anal.},
  volume  = {53},
  year    = {2020},
  pages   = {562--591}
}

@article{HeinleinSmetana2025,
  author  = {A. Heinlein and K. Smetana},
  title   = {Algebraic construction of adaptive coarse spaces for two-level {S}chwarz preconditioners},
  journal = {SIAM J. Sci. Comput.},
  volume  = {47},
  number  = {2},
  year    = {2025},
  pages   = {A1170--A1197}
}

@article{AlDaasEtAl2025,
  author  = {H. {Al Daas} and P. Jolivet and F. Nataf and P.-H. Tournier},
  title   = {A robust algebraic two-level {S}chwarz preconditioner for sparse matrices},
  journal = {SIAM J. Sci. Comput.},
  volume  = {47},
  number  = {4},
  year    = {2025},
  pages   = {A2378--A2402}
}

@article{ZhouZhongYeChung2026,
  author  = {Zhou, Yingjie and Zhong, Xiang and
             Ye, Changqing and Chung, Eric T.},
  title   = {Efficient multiscale methods for highly
             heterogeneous spatial network models},
  journal = {Comput. Methods Appl. Math.},
  volume  = {26},
  number  = {3},
  pages   = {493--521},
  year    = {2026}
}
\end{document}